\documentclass[11pt]{article}

\usepackage[margin=1in]{geometry}
\usepackage{amsmath,amssymb,amsthm,mathtools}
\usepackage{mathrsfs}
\usepackage{microtype}
\usepackage{booktabs}
\usepackage{longtable}
\usepackage{array}
\usepackage{enumitem}
\usepackage[hidelinks]{hyperref}

\allowdisplaybreaks

\newtheorem{theorem}{Theorem}[section]
\newtheorem{lemma}[theorem]{Lemma}
\newtheorem{proposition}[theorem]{Proposition}
\newtheorem{corollary}[theorem]{Corollary}

\newtheorem{remark}[theorem]{Remark}
\newtheorem{example}[theorem]{Example}

\DeclareMathOperator{\ad}{ad}
\DeclareMathOperator{\End}{End}
\DeclareMathOperator{\Sing}{Sing}

\DeclareMathOperator{\rank}{rank}

\newcommand{\C}{\mathbb C}
\newcommand{\Z}{\mathbb Z}

\newcommand{\PBW}{\mathrm{PBW}}
\newcommand{\st}{\mathrm{st}}

\newcommand{\cP}{\mathcal P}

\newcommand{\scrD}{\mathscr D}
\newcommand{\floor}[1]{\left\lfloor #1\right\rfloor}

\title{PBW differential operators and singular Whittaker modules for \texorpdfstring{$W_1$}{W1}}
\author{Efrain Diaz\thanks{Department of Mathematics, University of Texas at Arlington, Arlington, Texas 76019, USA. E-mail: \texttt{efrain.diaz@uta.edu}} \and
Dimitar Grantcharov\thanks{Department of Mathematics, University of Texas at Arlington, Arlington, Texas 76019, USA. E-mail: \texttt{grandim@uta.edu}}}
\date{}

\begin{document}
\maketitle

\begin{abstract}
We introduce a family of PBW differential operators and use
them to study singular Whittaker modules for the Lie algebra
of polynomial vector fields on the affine line. These operators
give explicit recursive formulas for singular vectors in the
universal singular Whittaker module. In each standard degree,
we construct bases compatible with the PBW filtration and
compute the filtered dimensions. We also introduce a natural
two-parameter family of non-weight singular Whittaker modules
and establish a necessary and sufficient condition for their
simplicity. For the associated cyclic modules, we determine
the composition series for all parameter values.
\end{abstract}



\section{Introduction}

In this paper we focus on the Lie algebra $W_1=\operatorname{Der}\C[t]$
of polynomial vector fields on the affine line. It is the first in the
series of classical Witt algebras of Cartan type. The study of these infinite-dimensional 
Lie algebras goes back to Cartan's work on Lie algebras of vector
fields, and their representation theory has been studied extensively
over the past several decades. The simple weight $W_1$-modules with
finite-dimensional weight spaces were classified by Mathieu
\cite{Mathieu}. For the higher-rank Lie algebras $W_n$, $n>1$, the
corresponding classification was completed in
\cite{GrantcharovSerganova}.

In recent years, non-weight representations of
infinite-dimensional Lie algebras have attracted considerable
attention; see, for example,
\cite{AdamovicLuZhao,BuzagloEtAl,FutornyGuoXueZhao,
GuoLiuLuZhao,LiuLuZhao,MazorchukZhao,TanZhao,TanZhao2018}.
Whittaker modules
provide a natural source of such representations. For the
Whittaker pair $(W_1,\C w_{-1})$, the nonsingular case is well
understood. A classification of the simple Whittaker $W_1$-modules
with finite-dimensional Whittaker space and nonzero character
was established in \cite{ZhaoLiu}. An explicit PBW basis for
the endomorphism algebra of the universal nonsingular Whittaker
module was later obtained in \cite{LiuZhao2024}.

In this paper, we initiate the study of non-weight singular
Whittaker modules for $W_1$. Our main tool is a new recursive
description of the action of $w_{-1}$ on ordered PBW monomials.
We construct formal differential operators which represent
the adjoint and left actions of $w_{-1}$ and record all terms
produced by PBW reordering, including the mixed differential
terms on ordered PBW monomials involving any fixed finite set
of generators.

The ordered PBW basis identifies the universal Whittaker
module $M_a$, as a vector space, with a polynomial algebra.
Under this identification, the Whittaker space is the kernel
of the formal differential operator representing $w_{-1}-a$.
For $a=0$, we determine the kernel of its first-order part
in each standard degree and PBW degree and use the
higher-order terms to construct singular vectors recursively
from their leading PBW components.
Theorem~\ref{thm-main-basis} shows that the singular space
in each standard degree $N$ is a free right $\C[w_0]$-module
with a basis indexed by the partitions of $N$ with no part
equal to $1$. In particular,
\[
\rank_{\C[w_0]}\Sing_N(M_0)=p(N)-p(N-1),
\]
where $p(N)$ is the partition function and $p(-1)=0$.
We also give explicit formulas for singular vectors in PBW
degrees two and three. For nonsingular characters, the same
methods recover the known description of the Whittaker space,
with a basis indexed by all partitions.

We apply our methods to a natural two-parameter family
of non-weight singular Whittaker modules
$\mathcal T(\alpha,\beta)$ and their cyclic submodules
$L(\alpha,\beta)=U(W_1)\cdot1$.
The family $\mathcal T(\alpha,\beta)$ admits two constructions.
The first construction restricts a fixed module over the
second Weyl algebra $\mathcal D_2$ along the tensor-density
homomorphisms $\rho_{\alpha,\beta}:U(W_1)\to\mathcal D_2$.
The second uses the tensor homomorphism
$U(W_1)\to\mathcal D_1\otimes U(W_{\geq0})$
of \cite{BilligIngallsNasr,XueLu}, where $\mathcal D_1$
is the first Weyl algebra.
The Whittaker spaces of $\mathcal T(\alpha,\beta)$ and
$L(\alpha,\beta)$ are free of rank one over $\C[w_0]$.
Using our formulas for the quadratic singular operators,
we show that both modules are simple precisely when
$\alpha\neq1$ and $\beta\neq1$. When $\alpha=1$ or
$\beta=1$, the Weyl algebra realization gives natural
nonsplit exact sequences with tensor density modules
as quotients. Restricting these sequences to the cyclic
submodules allows us to determine the composition series
and socles of $L(\alpha,\beta)$ for all $\alpha$ and $\beta$.
We hope to extend these methods to singular Whittaker
modules whose Whittaker spaces are free of higher rank
over $\C[w_0]$.

Related constructions using Weyl algebras appear in
\cite{AdamovicPedicTomic}, where generalized Whittaker modules
for $\widehat{\mathfrak{gl}}$ and the vertex algebra
$\mathcal W_{1+\infty}$ at central charge $-1$ are studied.
In particular, their Whittaker vectors and irreducible
quotients are determined, providing a parallel to our use
of Weyl algebra realizations to determine module structure.

A further motivation for our work comes from the representation
theory of the Virasoro algebra $\mathrm{Vir}$. Singular vectors
and Whittaker modules for $\mathrm{Vir}$ have been studied
extensively; see, for example,
\cite{FeiginFuchs,OndrusWiesner,Watts} and the recent work
\cite{AdamovicMoller}.
The assignment $w_j\mapsto L_{-j}$ identifies $W_1$ with
the subalgebra of $\mathrm{Vir}$ spanned by $L_n$, $n\leq1$.
After specializing the right $w_0$-action to a scalar,
our singular vectors give vectors annihilated by $L_1$
in Verma modules over $\mathrm{Vir}$.
We leave the extension of our PBW formulas to the $L_2$-action
and their application to the construction of singular and
Whittaker vectors in $\mathrm{Vir}$-modules for future work.

The paper is organized as follows.
Section~\ref{sec-w1-whittaker} recalls the basic definitions
and introduces the two-parameter modules.
Sections~\ref{sec-ordered-operators}
and~\ref{sec-whittaker-equation} construct the PBW
differential operators and derive the Whittaker equation.
Sections~\ref{sec-delta} and~\ref{sec-main-basis} construct
singular vectors and establish the basis and dimension
formulas. Section~\ref{sec-nonsingular} treats nonsingular
characters, and Section~\ref{sec-explicit} gives explicit
formulas in PBW degrees two and three.
Section~\ref{sec-simple-singular-family} determines the
simplicity and structure of the two-parameter modules.
Finally, Section~\ref{sec-further-applications} discusses
annihilators in connection with \cite{ConleyGoode} and
possible applications to modules of the Virasoro algebra.

\subsection*{Acknowledgements}
The second author is partially supported by Simons Collaboration Grant 855678. We thank Dra\v{z}en Adamovi\'c and Libor~K\v{r}i\v{z}ka 
for helpful comments on the manuscript.

\section{Preliminaries on \texorpdfstring{$W_1$}{W1} and its Whittaker modules}
\label{sec-w1-whittaker}

\subsection{Notation and conventions}
\label{subsec-notation-conventions}

All vector spaces, Lie algebras, associative algebras, and modules are over
$\C$.  For a Lie algebra $\mathfrak g$, we denote by $U(\mathfrak g)$ its
universal enveloping algebra. All associative algebras are unital, and all modules are left modules.  For $z\in\C$ and $m\geq0$, we use the
polynomial binomial coefficient
\[
\binom{z}{m}
=
\frac{z(z-1)\cdots(z-m+1)}{m!},
\]
with the usual convention that an empty product equals $1$.

\subsection{The Lie algebra \texorpdfstring{$W_1$}{W1}}
\label{subsec-w1}

Let
\[
W_1=\operatorname{Der}\C[t]
=\bigoplus_{j\geq-1}\C w_j,
\qquad
w_j:=t^{j+1}\frac{d}{dt}.
\]
We consider $W_1$ as a Lie algebra under the commutator of derivations.
Equivalently, $W_1$ has basis $w_j$, $j\geq-1$, with defining relations
\[
[w_i,w_j]=(j-i)w_{i+j}
\]
whenever $i,j\geq-1$ and $i+j\geq-1$, together with
$[w_{-1},w_{-1}]=0$.  We also put
\[
W_{\geq0}:=\bigoplus_{j\geq0}\C w_j.
\]
A $W_1$-module $M$ is called a \emph{weight module} if $w_0$ acts
semisimply on $M$, equivalently, if
\[
M=\bigoplus_{\lambda\in\C}M_\lambda,
\qquad
M_\lambda:=\{v\in M:w_0v=\lambda v\}.
\]

We will repeatedly use the following commutation identity, which is easy
to verify by induction on $m$:
\begin{equation}
\label{eq-basic-commutation}
w_a w_b^m
=
w_b^m w_a
-
\sum_{r=1}^{m}
\binom{m}{r}
\left(\prod_{\nu=0}^{r-1}(a-b+\nu b)\right)
w_{a+rb}w_b^{m-r},
\end{equation}
for $a\geq-1$, $b\geq0$, and $m\geq0$.
We fix the PBW order
\begin{equation}
\label{eq-pbw-order}
\cdots\prec w_2\prec w_1\prec w_0\prec w_{-1}.
\end{equation}
Thus ordered monomials have the factors with larger indices on the left.

\subsection{Universal Whittaker modules}
\label{subsec-universal-whittaker}

Let $\mathfrak n:=\C w_{-1}$.  For $a\in\C$, let $\C_a$ be the one-dimensional $\mathfrak n$-module on
which $w_{-1}$ acts by $a$, and set
\[
M_a
:=
U(W_1)\otimes_{U(\mathfrak n)}\C_a
\cong
U(W_1)/U(W_1)(w_{-1}-a).
\]
Let $v_a$ be the image of $1$ in $M_a$.  Then $M_a$ is generated by $v_a$ with
relation $w_{-1}v_a=av_a$. For a $W_1$-module $M$, its \emph{Whittaker space of type $a$} is
\[
\operatorname{Wh}_a(M)
:=
\{v\in M:(w_{-1}-a)v=0\}.
\]
Its elements are called \emph{Whittaker vectors of type $a$}.  A $W_1$-module
is called a \emph{Whittaker module of type $a$} if $w_{-1}-a$ acts locally
nilpotently.  We call the character singular when $a=0$ and
nonsingular when $a\neq0$.  For $a=0$, we also write
$\operatorname{Sing}(M):=\operatorname{Wh}_0(M)$.

The module $M_a$ has the usual universal property: every $W_1$-module
generated by a vector in $\operatorname{Wh}_a(M)$ is a quotient of $M_a$.
The PBW theorem and \eqref{eq-pbw-order} give the standard vector-space
identification $M_a\cong U(W_{\geq0})$.

\subsection{Two-parameter singular Whittaker modules}
\label{subsec-two-parameter-modules}
In this subsection, we introduce a two-parameter family of singular
Whittaker modules $\mathcal T(\alpha,\beta)$ arising from the general
tensor-module construction; see Remark~\ref{rem-two-parameter-tensor}.
We use a Weyl-algebra realization that is better suited to the
differential-operator methods of this paper.

For $\gamma\in\C$, the \emph{tensor-density $W_1$-module}
$\mathcal F_\gamma=\C[t]$ has action
$f(t)\partial_t\cdot h(t)=fh'+\gamma f'h$; see, for example,
\cite[Section~1]{ConleyMartin}.
We next use the differential-operator formula for the diagonal action on
$\mathcal F_\alpha\otimes\mathcal F_\beta$ to introduce a natural
two-parameter family of singular Whittaker $W_1$-modules.

Let $\mathcal D_2$ be the Weyl algebra generated by
$X,Y,\partial_X,\partial_Y$, with
$[\partial_X,X]=[\partial_Y,Y]=1$ and all other pairs of generators
commuting. For $\alpha,\beta\in\C$, the diagonal action defines an algebra
homomorphism
\begin{equation}
\label{eq-density-map}
\begin{aligned}
\rho_{\alpha,\beta}:U(W_1)&\longrightarrow\mathcal D_2,\\
f(t)\partial_t&\longmapsto
f(X)\partial_X+f(Y)\partial_Y+\alpha f'(X)+\beta f'(Y).
\end{aligned}
\end{equation}
The natural $\mathcal D_2$-module $\C[X,Y]$, equipped with the
$W_1$-action defined by $\rho_{\alpha,\beta}$, is isomorphic to
$\mathcal F_\alpha\otimes\mathcal F_\beta$.
This homomorphism is a special case of 
\cite[Proposition~5.9]{PhamOrbit}. In the notation of that paper, it is
obtained from $\Psi_{(1,1)}$ by letting the two degree-zero generators
act by $\alpha$ and $\beta$, respectively.

Consider the delta $\mathcal D_2$-module $V$ supported on the affine line
$Y-X=1$. We realize $V$ on $\C[x,y]$ with action
\begin{equation}
\label{action-X-Y}
X=x,\qquad Y=x+1-\partial_y,\qquad
\partial_X=\partial_x-y,\qquad \partial_Y=y.
\end{equation}
Here $x,y$ act by multiplication and $\partial_x,\partial_y$ by ordinary
differentiation.
We define
\[
\mathcal T(\alpha,\beta):=\operatorname{Res}_{\rho_{\alpha,\beta}}V,
\qquad
L(\alpha,\beta):=U(W_1)\cdot1\subseteq\mathcal T(\alpha,\beta).
\]
Set
\[
H:=y-y\partial_y+\alpha+\beta-1.
\]
Then $w_{-1}$ and $w_0$ act on $V$ by
\begin{equation}
\label{eq-two-parameter-w0}
w_{-1}=\partial_x,\qquad w_0=x\partial_x+H.
\end{equation}

\begin{proposition}
\label{prop-two-parameter-whittaker}
For all $\alpha,\beta\in\C$, the modules $\mathcal T(\alpha,\beta)$
and $L(\alpha,\beta)$ are singular Whittaker $W_1$-modules, with
\[
\operatorname{Wh}_0\mathcal T(\alpha,\beta)
=\operatorname{Wh}_0L(\alpha,\beta)
=\C[y]=\C[w_0]\cdot1.
\]
Both modules are free over $\C[w_0]$, and their common Whittaker
space has rank one. In particular, neither is a weight module.
\end{proposition}

\begin{proof}
Since $w_{-1}=\partial_x$, it acts locally nilpotently on both
modules, and
$\operatorname{Wh}_0\mathcal T(\alpha,\beta)=\C[y]$.
For every $j\geq0$, the polynomial $w_0^j1=H^j1$ is monic of degree
$j$ in $y$. These polynomials form a basis of $\C[y]$ and belong to
$L(\alpha,\beta)$, proving the assertions about the Whittaker spaces.
More generally, for $i,j\geq0$, we have
\[
w_0^jx^i=x^i(H+i)^j1,
\]
where $(H+i)^j1$ is monic of degree $j$ in $y$. Consequently,
$\mathcal T(\alpha,\beta)$ is free over $\C[w_0]$ with basis
$\{x^i:i\geq0\}$:
\[
\mathcal T(\alpha,\beta)
=\bigoplus_{i\geq0}\C[w_0]\cdot x^i.
\]
Its submodule $L(\alpha,\beta)$ is also free, since $\C[w_0]$
is a principal ideal domain. Thus neither module contains a
nonzero $w_0$-eigenvector, and neither is a weight module.
\end{proof}

\begin{remark} \label{rem-two-parameter-tensor}
The module $\mathcal T(\alpha,\beta)$ also admits a realization
through the tensor-module construction introduced independently by
Xue--L\"u \cite[Lemmas~3.2--3.3]{XueLu} and
Billig--Ingalls--Nasr \cite[Theorem~3.1]{BilligIngallsNasr};
see also \cite[Theorem~3.2]{ZhaoLiu} and
\cite[Lemma~4.1]{LiuLi}.
Take the natural Weyl-algebra module $\C[x]$ and the
$W_{\geq0}$-module $\C[s]$ with action
\[
w_0g(s)=sg(s),\qquad
w_kg(s)=\bigl(s-\alpha-k(1-\beta)\bigr)g(s-k),
\qquad k\geq1.
\]
The resulting tensor module is isomorphic to
$\mathcal T(\alpha,\beta)$ via
\begin{equation}
\label{eq-shift-coordinates}
\C[x,s]\longrightarrow V,\qquad
x^if(s)\longmapsto x^if(H)1.
\end{equation}
A direct calculation using \eqref{eq-density-map} gives the action
in these coordinates:
\begin{equation}
\label{eq-two-parameter-shift-action}
\begin{aligned}
w_{-1}F(x,s)&=\partial_xF(x,s),\\
w_nF(x,s)&=x^{n+1}\partial_xF(x,s)+(n+1)x^nsF(x,s)\\
&\quad+\sum_{k=1}^{n}\binom{n+1}{k+1}x^{n-k}
\bigl(s-\alpha-k(1-\beta)\bigr)F(x,s-k),
\qquad n\geq0.
\end{aligned}
\end{equation}
We study the cyclic submodule $L(\alpha,\beta)$ in
Section~\ref{sec-simple-singular-family}.
\end{remark}

\subsection{Polynomial notation used in the paper}
\label{subsec-polynomial-notation}

Throughout the paper, we use the following commutative polynomial algebras:
\[
P:=\C[x_{-1},x_0,x_1,\ldots],
\qquad
P^+:=\C[x_0,x_1,x_2,\ldots],
\qquad
R:=\C[x_1,x_2,\ldots].
\]
The ordered PBW bases give vector-space identifications
$U(W_1)\simeq P$ and $M_a\simeq P^+$.
We identify $R$ with the quotient $P^+/(x_0)$.
On $P^+$ we use the standard and PBW degrees
\[
\deg_{\st}x_j=j,
\qquad
\deg_{\PBW}x_j=1,
\qquad j\geq0.
\]
We write $P^+[N]$ for the homogeneous component of $P^+$ of standard
degree $N$, and $P_{N,d}\subseteq P^+[N]$ for its homogeneous component
of PBW degree $d$; by convention, $P_{N,d}=0$ if $N<0$ or $d<0$.
Finally, $\cP$ denotes the set of all partitions, including the empty
partition, and $\cP_{\geq2}(N)$ denotes the set of partitions of $N$
with no part equal to $1$.
We write $p(N)$ for the number of partitions of $N$, with $p(-1):=0$.

\section{Ordered PBW differential operators for \texorpdfstring{$W_1$}{W1}}
\label{sec-ordered-operators}

\subsection{PBW normal-ordered lifts}
\label{subsec-pbw-normal-lifts}

Define a linear isomorphism
\[
\Phi:P\longrightarrow U(W_1)
\]
by
\[
\Phi(x_{i_1}^{m_1}\cdots x_{i_s}^{m_s})
 =w_{i_1}^{m_1}\cdots w_{i_s}^{m_s}
\quad\text{when}\quad i_1>\cdots>i_s.
\]
For a linear operator $T$ on $P$, define its \emph{PBW normal-ordered
lift} by
\[
\mathcal N(T):=\Phi T\Phi^{-1}.
\]
We also apply $\mathcal N$ to formal differential operators that act
locally finitely on every polynomial under consideration.  Thus, for
example,
\[
\mathcal N(x_s\partial_j^r)(w_j^m)
 =\frac{m!}{(m-r)!}\Phi(x_sx_j^{m-r})
\]
when $r\leq m$.

\subsection{The one-variable operator $A_j$}
\label{subsec-one-variable-operator}

For $j>0$, define
\begin{equation}
\label{eq-one-variable-A}
A_j:=(j+1)x_{j-1}\partial_j+
\sum_{r=2}^{\infty}\frac{r-1}{r!}
\left(\prod_{\nu=0}^{r-1}(-1-j+\nu j)\right)x_{rj-1}\partial_j^r.
\end{equation}
The series acts locally finitely on $\C[x_j]$. The following proposition explains the importance of $A_j$.
\begin{proposition}
\label{prop-one-variable}
For every $j>0$,
\begin{align}
\ad(w_{-1})\big|_{\C[w_j]}
 &=\mathcal N(A_j)\big|_{\C[w_j]},\notag\\
\label{eq-one-variable-left}
w_{-1}\big|_{\C[w_j]}
 &=\mathcal N(x_{-1}+A_j)\big|_{\C[w_j]}.
\end{align}
Here $w_{-1}$ in \eqref{eq-one-variable-left} denotes left
multiplication.
\end{proposition}

\begin{proof}
Apply \eqref{eq-basic-commutation} with $a=-1$ and $b=j$, and put
\[
P_r:=\prod_{\nu=0}^{r-1}(-1-j+\nu j).
\]
Then
\[
[w_{-1},w_j^m]
=(j+1)m w_{j-1}w_j^{m-1}
-\sum_{r=2}^{m}\binom{m}{r}P_r w_{rj-1}w_j^{m-r}.
\]
Applying \eqref{eq-basic-commutation} once more to
$w_{j-1}w_j^{m-1}$ and using
$P_r=-(j+1)\prod_{\nu=0}^{r-2}(-1+\nu j)$ gives
\[
(j+1)m w_{j-1}w_j^{m-1}
=(j+1)m w_j^{m-1}w_{j-1}
+\sum_{r=2}^{m}r\binom{m}{r}P_r w_{rj-1}w_j^{m-r}.
\]
Substitution in the preceding formula yields the formula for $\mathcal N(A_j)(w_j^m)$.  The second identity follows
from 
$w_{-1}u=uw_{-1}+[w_{-1},u]$ and
$\mathcal N(x_{-1})(u)=uw_{-1}$ for $u\in\C[w_j]$.
\end{proof}

\subsection{PBW reordering maps}
\label{subsec-pbw-reordering}

We adopt the following notational convention throughout the paper. For a fixed strictly decreasing sequence
$j_1>j_2>\cdots>j_n > 0$, we write
\[
\C[w_{j_r},\ldots,w_{j_n}]
:=\Phi(\C[x_{j_r},\ldots,x_{j_n}]),
\qquad 1\leq r\leq n.
\]
This is the vector subspace of $U(W_1)$ spanned by the corresponding
ordered PBW monomials; it need not be an associative subalgebra.

For $1\leq r\leq n$, let
\[
\mathcal E_r
:=\left(\bigoplus_{s\geq-1}\C x_s\right)
[[\partial_{j_r},\ldots,\partial_{j_n}]].
\]
An element of $\mathcal E_r$ is a formal sum
\[
B=\sum_{\alpha}v_\alpha
\partial_{j_r}^{\alpha_r}\cdots\partial_{j_n}^{\alpha_n},
\]
where each $v_\alpha$ is a finite linear combination of the $x_s$.
Equivalently,
\[
B=\sum_{s\geq-1}x_sB_s,
\qquad
B_s\in\C[[\partial_{j_r},\ldots,\partial_{j_n}]],
\]
with only finitely many nonzero coefficient indices for every fixed
derivative monomial. For each polynomial in $P$, only finitely many summands act nontrivially.

For $j>0$ and $s\geq-1$, define
\[
E_j(x_s)
:=
\sum_{k=0}^{\infty}\frac{1}{k!}
\left(\prod_{\nu=0}^{k-1}(s-j+\nu j)\right)
x_{s+kj}\partial_j^k.
\]
For $B=\sum_{s\geq-1}x_sB_s$ satisfying the finiteness condition
above, with each $B_s$ a scalar formal series in derivatives other
than $\partial_j$, set
\[
E_j(B):=\sum_{s\geq-1}E_j(x_s)B_s.
\]

Identifying the coefficient space with $W_1$ by $x_s\mapsto w_s$,
we may write $E_j=\exp\bigl(\partial_j\ad(w_j)\bigr)$,
where $\ad(w_j)$ acts only on the coefficients and $\partial_j$
is treated as a central formal parameter.
The following lemma gives the corresponding PBW reordering identity.
It follows from \eqref{eq-basic-commutation} with $a=s$ and $b=j$.

\begin{lemma}
\label{lem-reorder-one-coefficient}
Let $j>0$, $s\geq j$, and $m\geq0$.  Then
\begin{equation}
\label{eq-reorder-one-coefficient}
w_j^m w_s
=\mathcal N(E_j(x_s))(w_j^m).
\end{equation}
\end{lemma}

For $1\leq r<n$, define the \emph{PBW reordering map}
\begin{equation}
\label{eq-pi-definition}
\pi_r:\mathcal E_{r+1}\to\mathcal E_r,\qquad
\sum_{s\geq-1}x_sB_s\mapsto
\sum_{-1\leq s\leq j_r}x_sB_s
+\sum_{s>j_r}E_{j_r}(x_sB_s).
\end{equation}

\begin{lemma}
\label{lem-pi-reordering}
Let $B\in\mathcal E_{r+1}$, $m\geq0$, and
$u\in\C[w_{j_{r+1}},\ldots,w_{j_n}]$.  Then
\begin{equation}
\label{eq-pi-reordering}
w_{j_r}^m\mathcal N(B)(u)
=
\mathcal N(\pi_r(B))(w_{j_r}^mu).
\end{equation}
\end{lemma}

\begin{proof}
By linearity and local finiteness, it suffices to take
$B=x_s\partial^\alpha$, where $\partial^\alpha$ involves only
$\partial_{j_{r+1}},\ldots,\partial_{j_n}$, and to take $u$ to be an
ordered PBW monomial. Write
$\mathcal N(\partial^\alpha)(u)=c\,u'$, where $u'$ is an ordered
monomial in $w_{j_{r+1}},\ldots,w_{j_n}$.
If $c=0$, both sides vanish, so assume $c\ne0$.

If $s\leq j_r$, no reordering with $w_{j_r}^m$ is required, and both
sides of \eqref{eq-pi-reordering} equal
$c\,\Phi(x_{j_r}^m x_s\Phi^{-1}(u'))$.

If $s>j_r$, then $\mathcal N(B)(u)=c\,w_su'$.
Lemma~\ref{lem-reorder-one-coefficient} gives
\[
w_{j_r}^m\mathcal N(B)(u)
=c\sum_{k=0}^{m}\binom{m}{k}
\left(\prod_{\nu=0}^{k-1}(s-j_r+\nu j_r)\right)
w_{s+kj_r}w_{j_r}^{m-k}u'.
\]
Since
$\partial_{j_r}^k(x_{j_r}^m)
=\frac{m!}{(m-k)!}x_{j_r}^{m-k}$
and each product on the right is PBW ordered, this sum equals
$\mathcal N(E_{j_r}(x_s\partial^\alpha))(w_{j_r}^mu)$.
The definition of $\pi_r$ now gives \eqref{eq-pi-reordering}.
\end{proof}

\subsection{The operators \texorpdfstring{$A_{j_1,\ldots,j_n}$ and $D_{j_1,\ldots,j_n}$}{A and D}}
\label{subsec-A-D-operators}

Starting with the one-variable operator $A_{j_n}$ from
\eqref{eq-one-variable-A}, define recursively
\begin{equation}
\label{eq-AJ-recursion}
A_{j_r,\ldots,j_n}
:=A_{j_r}+\pi_r(A_{j_{r+1},\ldots,j_n}),
\qquad r=n-1,\ldots,1.
\end{equation}
Equivalently,
\begin{equation}
\label{eq-AJ-expanded-recursion}
A_{j_1,\ldots,j_n}
=
A_{j_1}+\pi_1(A_{j_2})+
\pi_1\pi_2(A_{j_3})+\cdots+
\pi_1\cdots\pi_{n-1}(A_{j_n}).
\end{equation}
Set also
\[
D_{j_1,\ldots,j_n}:=x_{-1}+A_{j_1,\ldots,j_n}.
\]

\begin{theorem}
\label{thm-general-ordered-action}
For every strictly decreasing sequence $j_1>\cdots>j_n>0$,
\begin{align}
\label{eq-general-ad}
\ad(w_{-1})\big|_{\C[w_{j_1},\ldots,w_{j_n}]}
&=
\mathcal N(A_{j_1,\ldots,j_n})
 \big|_{\C[w_{j_1},\ldots,w_{j_n}]},\\
\label{eq-general-left}
w_{-1}\big|_{\C[w_{j_1},\ldots,w_{j_n}]}
&=
\mathcal N(D_{j_1,\ldots,j_n})
 \big|_{\C[w_{j_1},\ldots,w_{j_n}]}.
\end{align}
\end{theorem}

\begin{proof}
We prove \eqref{eq-general-ad} by  induction on the number of
variables.  The one-variable case is
Proposition~\ref{prop-one-variable}.  Suppose that the result is known
for $(j_{r+1},\ldots,j_n)$ and put $j=j_r$.  It suffices to consider $w_j^mu$, where $m\geq0$ and $u$ is
an ordered PBW monomial in
$w_{j_{r+1}},\ldots,w_{j_n}$.  The derivation
rule gives
\[
[w_{-1},w_j^mu]
=[w_{-1},w_j^m]u+w_j^m[w_{-1},u].
\]
By the one-variable formula,
\[
[w_{-1},w_j^m]=\mathcal N(A_j)(w_j^m).
\]
Every PBW factor in $\mathcal N(A_j)(w_j^m)$ has index at least
$j-1$, while every factor in $u$ has index at most
$j_{r+1}\leq j-1$.  Thus right multiplication by $u$ preserves PBW order. Since $A_j$
differentiates only with respect to $x_j$, we obtain
\[
\mathcal N(A_j)(w_j^m)u
=
\mathcal N(A_j)(w_j^mu).
\]
The induction hypothesis and Lemma~\ref{lem-pi-reordering} imply
\[
w_j^m[w_{-1},u] = w_j^m\mathcal N(A_{j_{r+1},\ldots,j_n})(u) = \mathcal N\bigl(\pi_r(A_{j_{r+1},\ldots,j_n})\bigr)
  (w_j^mu).
\]
Together with \eqref{eq-AJ-recursion}, this proves
\eqref{eq-general-ad}.

The identity \eqref{eq-general-left} follows from \eqref{eq-general-ad},
since $\mathcal N(x_{-1})$ is right multiplication by $w_{-1}$.
\end{proof}

\begin{remark}
Formal differential realizations of universal  enveloping algebras of
finite-dimensional Lie algebras are known; see
\cite{DurovEtAl,FeinsilverSchott}. Durov et al.\ also describe the
construction using an ordered PBW map; see
\cite[Section~10.12]{DurovEtAl}.
Here the reordering maps $E_j$ and $\pi_r$ give explicit recursive
formulas for the operators $A_{j_1,\ldots,j_n}$ and
$D_{j_1,\ldots,j_n}$. Their PBW normal-ordered lifts realize,
respectively, $\ad(w_{-1})$ and left multiplication by $w_{-1}$
on the ordered PBW subspace $\C[w_{j_1},\ldots,w_{j_n}]$
for every strictly decreasing sequence $j_1>\cdots>j_n>0$.
To our knowledge, this explicit recursion for $W_1$ has not
appeared previously.
\end{remark}

\begin{example}
\label{ex-two-variable-recovery}
Let $a>b>0$ and write
\[
A_b=\sum_{k\geq1}c_kx_{kb-1}\partial_b^k.
\]
Put $q=\floor{(a+1)/b}$.  Since $kb-1\leq a$ exactly when
$k\leq q$, the recursive formula becomes
\[
A_{a,b}
=A_a+
\sum_{k=1}^{q}c_kx_{kb-1}\partial_b^k
+
\sum_{k>q}c_kE_a(x_{kb-1})\partial_b^k.
\]
\end{example}

\begin{example}
\label{ex-three-variable-operator}
For integers $a>b>c>0$, formula \eqref{eq-AJ-expanded-recursion} becomes
\[
A_{a,b,c}=A_a+\pi_a(A_b)+\pi_a\pi_b(A_c),
\]
where $\pi_a$ and $\pi_b$ are the reordering maps in
\eqref{eq-pi-definition} corresponding to the indices $a$ and $b$,
respectively. More explicitly, write
\[
A_c=\sum_{r\geq1}c_r x_{rc-1}\partial_c^r.
\]
Then
\[
\pi_b(A_c)
=
\sum_{rc-1\leq b}c_rx_{rc-1}\partial_c^r
+
\sum_{rc-1>b}c_rE_b(x_{rc-1})\partial_c^r,
\]
where both sums range over integers $r\geq1$ satisfying the displayed
inequalities. To compute $\pi_a\pi_b(A_c)$, we expand each
$E_b(x_{rc-1})$ and apply $\pi_a$ to the resulting terms:
each term $x_sB_s$ is left unchanged when $s\leq a$ and
replaced by $E_a(x_s)B_s$ when $s>a$.
\end{example}

\begin{example}
\label{ex-three-variable-concrete}
Applying Theorem~\ref{thm-general-ordered-action} and then passing to
$M_0$ gives
\[
w_{-1}\bigl(w_4w_3^2w_2v_0\bigr)
={} \bigl(
4w_9w_2+4w_5w_4w_2+3w_4w_3^2w_1
+8w_4w_3w_2^2+5w_3^3w_2
\bigr)v_0.
\]
The first two terms arise from PBW reordering.
\end{example}

\section{Differential operators and Whittaker vectors}
\label{sec-whittaker-equation}
In this section we use the operators constructed above to express the Whittaker
condition $(w_{-1}-a)v=0$ in $M_a$ as a differential equation on $P^+$.

For $a\in\C$, the PBW isomorphism $\Phi$ induces a vector-space
isomorphism onto the universal Whittaker module $M_a$:
\[
\overline\Phi_a:P^+\longrightarrow M_a,
\qquad
\overline\Phi_a(f):=\Phi(f)v_a.
\] For $j_1>\cdots>j_k>0$, we use the
same symbol $A_{j_1,\ldots,j_k}$ for its $\C[x_0]$-linear extension to
$\C[x_0,x_{j_1},\ldots,x_{j_k}]$; this operator contains no $\partial_0$.
Define the translation and forward-difference operators in $x_0$ by \begin{align*}
(\tau_0f)(x_0,x_1,\ldots)
&:=f(x_0+1,x_1,\ldots),\\
\Delta_0&:=\tau_0-\operatorname{id}.
\end{align*}

\begin{theorem}
\label{thm-pbw-whittaker-action}
Let $a\in\C$, let $j_1>\cdots>j_k>0$, and let
$f\in\C[x_0,x_{j_1},\ldots,x_{j_k}]$.  Then
\begin{equation*}
(w_{-1}-a)\overline\Phi_a(f) =\overline\Phi_a\bigl(
(A_{j_1,\ldots,j_k}+a\Delta_0)f
\bigr).
\end{equation*}
Consequently,
\[
\overline\Phi_a(f)\in\operatorname{Wh}_a(M_a)
\quad\Longleftrightarrow\quad
(A_{j_1,\ldots,j_k}+a\Delta_0)f=0.
\]
\end{theorem}

\begin{proof}
Write
\[
f=\sum_{r\geq0}f_rx_0^r,
\qquad
f_r\in\C[x_{j_1},\ldots,x_{j_k}].
\]
Theorem~\ref{thm-general-ordered-action} gives
\[
[w_{-1},\Phi(f_r)]
=\mathcal N(A_{j_1,\ldots,j_k})(\Phi(f_r)).
\]
Moreover,
\[
w_{-1}w_0^r=(w_0+1)^rw_{-1}.
\]
Therefore
\[
\begin{aligned}
w_{-1}\Phi(f_r)w_0^rv_a
&=[w_{-1},\Phi(f_r)]w_0^rv_a
  +\Phi(f_r)w_{-1}w_0^rv_a\\
&=\overline\Phi_a\bigl(
  A_{j_1,\ldots,j_k}(f_r)x_0^r
  +a f_r(x_0+1)^r
  \bigr).
\end{aligned}
\]
Summing over $r$ and subtracting $a\overline\Phi_a(f)$ proves
the stated identity. The Whittaker criterion follows because
$\overline\Phi_a$ is an isomorphism.
\end{proof}

For fixed $N\geq1$, every polynomial of standard degree $N$ involves
only $x_0,x_1,\ldots,x_N$.  Define
\[
\scrD_N:=A_{N,N-1,\ldots,1},
\]
and set $\scrD_0:=0$.  Since $\scrD_N(P^+[N])\subseteq P^+[N-1]$,
these operators define a global locally finite operator
\[
\scrD:P^+\longrightarrow P^+,
\qquad
\scrD|_{P^+[N]}=\scrD_N.
\]
By Theorem~\ref{thm-pbw-whittaker-action}, the isomorphism
$\overline\Phi_a$ identifies $\operatorname{Wh}_a(M_a)$ with
$\ker(\scrD+a\Delta_0)$.

For the remainder of Sections~\ref{sec-whittaker-equation}--\ref{sec-main-basis}
we take $a=0$ and abbreviate
$\overline\Phi:=\overline\Phi_0$.
Then
\[
\overline\Phi(f)\in\operatorname{Sing}(M_0)
\quad\Longleftrightarrow\quad
\scrD_Nf=0
\qquad(f\in P^+[N]).
\]

\subsection{Expansion by differential order}
\label{subsec-differential-order}

The \emph{differential order} of a nonzero term
$v_\alpha\partial_1^{\alpha_1}\cdots\partial_N^{\alpha_N}$
is $|\alpha|:=\alpha_1+\cdots+\alpha_N$.
If
\[
B=\sum_\alpha v_\alpha
\partial_1^{\alpha_1}\cdots\partial_N^{\alpha_N},
\]
write $[B]_{\partial,r}$ for the sum of all terms with
$|\alpha|=r$, and put
\[
\scrD_N[r]:=[\scrD_N]_{\partial,r}.
\]

\begin{lemma}
\label{lem-structural-D}
For $N\geq1$ and $r\geq1$, the operator $\scrD_N[r]$ is
$\C[x_0]$-linear and satisfies
\[
\scrD_N[r](P_{N,d})\subseteq P_{N-1,d-r+1},
\qquad d\geq0.
\]
The first two differential-order components are
\begin{align}
\label{eq-delta-definition}
\scrD_N[1]
&=\delta_N:=\sum_{j=1}^{N}(j+1)x_{j-1}\partial_j,\\
\label{eq-D2}
\scrD_N[2]
&=\frac12\sum_{j=1}^{N}(j+1)x_{2j-1}\partial_j^2.
\end{align}
\end{lemma}

\begin{proof}
Every term of $A_j$ is a scalar multiple of
$x_{rj-1}\partial_j^r$ for some $r\geq1$, and therefore has
standard degree $-1$.

The definition of $E_a$ shows that the maps $\pi_s$ preserve
standard degree and linearity of the coefficients. Thus
$\scrD_N[r]$ has linear coefficients and standard degree $-1$.
No $\partial_0$ occurs, so $\scrD_N[r]$ is $\C[x_0]$-linear.
The asserted inclusion follows because the derivatives have
total order $r$ and the coefficients have PBW degree one.

The term of order one in $A_j$ is
$(j+1)x_{j-1}\partial_j$. Since $j-1<a$ for every $a>j$,
these terms are unchanged by the reordering maps. Summing over
$j$ gives \eqref{eq-delta-definition}.

The term of order two in $A_j$ is
$\frac12(j+1)x_{2j-1}\partial_j^2$.
Reordering terms of order at least two only adds terms of higher
order. Since the terms of order one are unchanged, the terms
of order two in $\scrD_N$ are precisely those from the
one-variable operators. This proves \eqref{eq-D2}.
\end{proof}

On $P^+$, set $\delta:=\sum_{j\geq1}(j+1)x_{j-1}\partial_j$.
The next proposition will be used for the explicit PBW-degree-three
formulas in Section~\ref{sec-explicit}.

\begin{proposition}
\label{prop-D3}
For $N\geq1$,
\[
\scrD_N[3]
=
\sum_{j=1}^{N}\frac{j^2-1}{3}x_{3j-1}\partial_j^3
+
\sum_{\substack{1\leq b<a\leq N\\ a<2b-1}}
\frac{(b+1)(2b-1-a)}{2}x_{a+2b-1}\partial_a\partial_b^2.
\]
\end{proposition}
\begin{proof}
By \eqref{eq-one-variable-A}, the coefficient of $\partial_j^3$
in $A_j$ is $\frac{j^2-1}{3}x_{3j-1}$, giving the first sum.

The terms of order one are unchanged by the reordering maps.
Hence the remaining terms in $\scrD_N[3]$ come from reordering
$\frac{b+1}{2}x_{2b-1}\partial_b^2$ for $b<a<2b-1$.
By the definition of $E_a$,
\[
\left[
E_a\left(\frac{b+1}{2}x_{2b-1}\partial_b^2\right)
\right]_{\partial,3}
=
\frac{(b+1)(2b-1-a)}{2}
x_{a+2b-1}\partial_a\partial_b^2.
\]
Summing over these pairs $(a,b)$ gives the second sum.
\end{proof}

\subsection{Recursion by PBW degree}
\label{subsec-pbw-recursion}

Let $M_0[N]:=\overline\Phi(P^+[N])$ denote the component of standard
degree $N$, and let $F_dM_0$ denote the filtration of $M_0$ induced
by the PBW filtration of $U(W_1)$. Put
\[
\Sing_N(M_0):=\Sing(M_0)\cap M_0[N],\qquad
\Sing_N^{\leq d}
:=\Sing_N(M_0)\cap F_dM_0.
\]

\begin{proposition}
\label{prop-pbw-recursion}
Let $N,d\geq1$ and
\[
f=f_d+f_{d-1}+\cdots+f_1,
\qquad
f_s\in P_{N,s}.
\]
Then $w_{-1}\overline\Phi(f)=0$ if and only if $\delta f_d=0$ and
\begin{equation}
\label{eq-pbw-recursion}
\delta f_s
=-\sum_{r=2}^{d-s+1}\scrD_N[r]f_{s+r-1},
\qquad s=d-1,d-2,\ldots,1.
\end{equation}
\end{proposition}

\begin{proof}
By Lemma~\ref{lem-structural-D},
$\scrD_N[r]f_q\in P_{N-1,q-r+1}$.
The component of PBW degree $d$ in $\scrD_Nf$ is therefore
$\delta f_d$, while its component of PBW degree $s$, for
$1\leq s<d$, is
\[
\delta f_s+
\sum_{r=2}^{d-s+1}\scrD_N[r]f_{s+r-1}.
\]
The component of PBW degree zero vanishes, since
$\scrD_N[r]f_q=0$ whenever $r>q$.
Thus $\scrD_Nf=0$ if and only if the stated equations hold.
\end{proof}

\section{Construction of singular vectors in \texorpdfstring{$M_0$}{M0}}
\label{sec-delta}

\subsection{The kernel of \texorpdfstring{$\delta$}{delta}}
\label{subsec-kernel-first-order}

We construct a basis of $\ker\delta$ by adapting the generating-series
method of \cite[Section~3.1]{KrizkaSomberg}, using elementary symmetric
polynomials in place of power-sum symmetric polynomials.

Define the formal power series
\[
X(t):=\sum_{j\geq0}\frac{x_j}{(j+1)!}t^j.
\]
A direct calculation gives
\begin{equation}
\label{eq-delta-X}
\delta X(t)=tX(t).
\end{equation}
Fix $d\geq1$, and let
$e_r=e_r(t_1,\ldots,t_d)$ be the $r$th elementary symmetric
polynomial. 
Since $X(t_1)\cdots X(t_d)$ is symmetric in $t_1,\ldots,t_d$,
it can be written uniquely as a formal power series in
$e_1,\ldots,e_d$:
\begin{equation}
\label{eq-H-expansion}
X(t_1)\cdots X(t_d)
=
\sum_{a_1,\ldots,a_d\geq0}
H^{(d)}_{a_1,\ldots,a_d}
e_1^{a_1}\cdots e_d^{a_d},
\end{equation}
where
\[
H^{(d)}_{a_1,\ldots,a_d}
\in P_{a_1+2a_2+\cdots+da_d,d}.
\]
\begin{lemma}
\label{lem-H-basis}
For fixed $N$ and $d$, the elements
\[
H^{(d)}_{a_1,\ldots,a_d},
\qquad
a_1+2a_2+\cdots+da_d=N,
\]
form a basis of $P_{N,d}$.  Moreover,
\begin{equation}
\label{eq-delta-H}
\delta H^{(d)}_{a_1,\ldots,a_d}
=
\begin{cases}
H^{(d)}_{a_1-1,a_2,\ldots,a_d},&a_1>0,\\
0,&a_1=0.
\end{cases}
\end{equation}
Consequently,
\begin{equation}
\label{eq-kernel-delta-basis}
\left\{
H^{(d)}_{0,a_2,\ldots,a_d}:
2a_2+\cdots+da_d=N
\right\}
\end{equation}
is a basis of
$\ker(\delta:P_{N,d}\to P_{N-1,d})$.
\end{lemma}
\begin{proof}
We have
\[
X(t_1)\cdots X(t_d)
=
\sum_{\lambda}
\frac{x_{\lambda_1}\cdots x_{\lambda_d}}
{(\lambda_1+1)!\cdots(\lambda_d+1)!}\,
m_\lambda(t_1,\ldots,t_d),
\]
where $\lambda=(\lambda_1,\ldots,\lambda_d)$ runs over partitions with
at most $d$ parts, with zeros added when necessary, and
\[
m_\lambda(t_1,\ldots,t_d)
:=
\sum_{\alpha}t_1^{\alpha_1}\cdots t_d^{\alpha_d}
\]
is the monomial symmetric polynomial, with the sum taken over the
distinct permutations $\alpha$ of $\lambda$.

For fixed $N$, the coefficients of the $m_\lambda$ with
$|\lambda|=N$ form a basis of $P_{N,d}$. Both these $m_\lambda$ and
the products $e_1^{a_1}\cdots e_d^{a_d}$ with
$a_1+2a_2+\cdots+da_d=N$ form bases of the homogeneous symmetric
polynomials of degree $N$ in $t_1,\ldots,t_d$. The corresponding
change of basis therefore shows that the coefficients
$H^{(d)}_{a_1,\ldots,a_d}$ with
$a_1+2a_2+\cdots+da_d=N$ form a basis of $P_{N,d}$.

By \eqref{eq-delta-X},
\[
\delta\bigl(X(t_1)\cdots X(t_d)\bigr)
=(t_1+\cdots+t_d)X(t_1)\cdots X(t_d)
=e_1X(t_1)\cdots X(t_d).
\]
Comparing coefficients in \eqref{eq-H-expansion} gives
\eqref{eq-delta-H}. The kernel statement follows.
\end{proof}

For $N\geq1$, define a right inverse of $\delta:P_{N,d}\longrightarrow P_{N-1,d}$ by 
\[
\rho_{N,d}:P_{N-1,d}\longrightarrow P_{N,d}, \qquad
\rho_{N,d}\bigl(H^{(d)}_{a_1,\ldots,a_d}\bigr)
:=H^{(d)}_{a_1+1,a_2,\ldots,a_d}.
\]
Indeed, by \eqref{eq-delta-H}, 
\begin{equation}
\label{eq-delta-rho}
\delta\rho_{N,d}=\operatorname{id}_{P_{N-1,d}}.
\end{equation}

\begin{corollary}
\label{cor-qdn}
Let
\[
q_d(N):=
\dim\ker(\delta:P_{N,d}\longrightarrow P_{N-1,d}).
\]
Then
\begin{align}
q_d(N)
&=\#\left\{(a_2,\ldots,a_d)\in\Z_{\geq0}^{d-1}:
2a_2+\cdots+da_d=N\right\},\notag\\
\label{eq-qdn-series}
\sum_{N\geq0}q_d(N)t^N
&=\frac{1}{(1-t^2)(1-t^3)\cdots(1-t^d)}.
\end{align}
For $d=1$, the denominator in \eqref{eq-qdn-series} is the empty
product and equals $1$.
\end{corollary}

\subsection{Singular vectors with a fixed leading component}
\label{subsec-canonical-singular}

In this subsection we solve the equations of Proposition~\ref{prop-pbw-recursion} using the
right inverses $\rho_{N,s}$.

Fix $d\geq1$ and
\[
\mathbf a=(a_2,\ldots,a_d)\in\Z_{\geq0}^{d-1},
\qquad
N:=2a_2+\cdots+da_d.
\]
Start with the highest PBW-degree term
\begin{equation}
\label{eq-canonical-top}
f_d(\mathbf a):=H^{(d)}_{0,a_2,\ldots,a_d}.
\end{equation}
For $N>0$, define successively, for
$s=d-1,d-2,\ldots,1$,
\begin{equation}
\label{eq-canonical-recursion}
f_s(\mathbf a)
:=-\rho_{N,s}\left(
\sum_{r=2}^{d-s+1}\scrD_N[r]f_{s+r-1}(\mathbf a)
\right).
\end{equation}
When $N=0$, put $f_s(\mathbf0)=0$ for $s<d$.  Finally, define
\[
S^{(d)}_{\mathbf a}v_0
:=\overline\Phi\left(\sum_{s=1}^{d}f_s(\mathbf a)\right).
\]
We use $S^{(d)}_{\mathbf a}$ for the corresponding PBW-ordered element
of $U(W_{\geq0})$.

In the next theorem, for PBW degree zero, we set
\[
\Sing_N^{\leq0}
=
\begin{cases}
\C v_0,&N=0,\\
0,&N>0.
\end{cases}
\]
\begin{theorem}
\label{thm-singular-lifting}
For every $d\geq1$ and every
$\mathbf a=(a_2,\ldots,a_d)\in\Z_{\geq0}^{d-1}$, the vector
$S^{(d)}_{\mathbf a}v_0$ is singular of standard degree
$N=2a_2+\cdots+da_d$ and PBW degree $d$. Its highest
PBW-degree component in polynomial coordinates is
$H^{(d)}_{0,a_2,\ldots,a_d}$.

For every $N\geq0$ and $d\geq1$, taking the component of PBW
degree $d$ in polynomial coordinates induces an isomorphism
\begin{equation}
\label{eq-graded-singular-isomorphism}
\frac{\Sing_N^{\leq d}}{\Sing_N^{\leq d-1}}
\xrightarrow{\ \sim\ }
\ker(\delta:P_{N,d}\longrightarrow P_{N-1,d}).
\end{equation}
Consequently, the classes of the vectors
\[
\left\{
S^{(d)}_{(a_2,\ldots,a_d)}v_0:
2a_2+\cdots+da_d=N
\right\}
\]
form a basis of $\Sing_N^{\leq d}/\Sing_N^{\leq d-1}$, and
\[
\dim\left(
\frac{\Sing_N^{\leq d}}{\Sing_N^{\leq d-1}}
\right)=q_d(N).
\]
\end{theorem}

\begin{proof}
By construction, $f_s(\mathbf a)\in P_{N,s}$ for $1\leq s\leq d$.
Lemma~\ref{lem-H-basis} shows that
$f_d(\mathbf a)=H^{(d)}_{0,a_2,\ldots,a_d}$ is nonzero and
$\delta f_d(\mathbf a)=0$. This proves the assertions about
the degrees and the highest PBW-degree component.

For $N>0$, applying $\delta$ to \eqref{eq-canonical-recursion}
and using \eqref{eq-delta-rho} gives
\eqref{eq-pbw-recursion}. Proposition~\ref{prop-pbw-recursion}
therefore implies that $S^{(d)}_{\mathbf a}v_0$ is singular.
For $N=0$, the defining polynomial is $x_0^d$, and
$\scrD_0(x_0^d)=0$, so the vector is again singular.

For $v\in\Sing_N^{\leq d}$, let $f_d$ be the component of PBW
degree $d$ of $\overline\Phi^{-1}(v)$. The equation
$\scrD_N\overline\Phi^{-1}(v)=0$ implies $\delta f_d=0$.
Moreover, $f_d=0$ if and only if
$v\in\Sing_N^{\leq d-1}$. Thus \eqref{eq-graded-singular-isomorphism}
is well defined and injective.

The classes of the vectors $S^{(d)}_{\mathbf a}v_0$ are sent to
the corresponding basis elements in \eqref{eq-kernel-delta-basis}.
Hence the map is surjective, and these classes form a basis
of the quotient. The dimension formula follows.
\end{proof}

\begin{remark}
\label{rem-lift-choice}
Replacing the maps $\rho_{N,s}$ in \eqref{eq-canonical-recursion}
by other right inverses gives singular vectors with the same
highest PBW-degree component. Any two such vectors differ by an
element of $\Sing_N^{\leq d-1}$. Thus their class in
$\Sing_N^{\leq d}/\Sing_N^{\leq d-1}$ is independent of the choice
of right inverses.
\end{remark}

\section{The  singular space in a fixed standard degree}
\label{sec-main-basis}

Right multiplication by $w_0$ is well defined on $M_0$, since
\[
U(W_1)w_{-1}w_0
=U(W_1)(w_0+1)w_{-1}
\subseteq U(W_1)w_{-1}.
\]
It commutes with the left $W_1$-action and preserves standard degree. Thus $\Sing_N(M_0)$ is a right $\C[w_0]$-module for every $N\geq0$.

\begin{lemma}
\label{lem-x0-compatibility}
For $d\geq2$,
\begin{equation}
\label{eq-H-x0}
H^{(d)}_{a_1,\ldots,a_{d-1},0}
=x_0H^{(d-1)}_{a_1,\ldots,a_{d-1}},
\end{equation}
and 
\begin{equation}
\label{eq-S-x0}
S^{(d)}_{(a_2,\ldots,a_{d-1},0)}v_0
=
S^{(d-1)}_{(a_2,\ldots,a_{d-1})}w_0v_0.
\end{equation}
\end{lemma}

\begin{proof}
Set $t_d=0$ in \eqref{eq-H-expansion}. Since $X(0)=x_0$,
\[
X(t_1)\cdots X(t_{d-1})X(0)
=x_0X(t_1)\cdots X(t_{d-1}).
\]
Also,
$e_r(t_1,\ldots,t_{d-1},0)=e_r(t_1,\ldots,t_{d-1})$ for $r<d$,
and $e_d(t_1,\ldots,t_{d-1},0)=0$. Comparing coefficients gives
\eqref{eq-H-x0}.

Put $N=\sum_{j=2}^{d-1}ja_j$. If $N=0$, both sides of
\eqref{eq-S-x0} equal $w_0^dv_0$ by definition. Assume $N>0$.
Let $f_s$ and $g_t$ be the components of PBW degrees $s$ and $t$
in the polynomial coordinates of
\[
S^{(d)}_{(a_2,\ldots,a_{d-1},0)}v_0
\quad\text{and}\quad
S^{(d-1)}_{(a_2,\ldots,a_{d-1})}v_0,
\]
respectively. We claim that
\[
f_s=x_0g_{s-1}\quad(2\leq s\leq d),
\qquad f_1=0.
\]

By \eqref{eq-H-x0} and the definition of the right inverses,
\[
\rho_{N,s}(x_0h)=x_0\rho_{N,s-1}(h)
\qquad
(h\in P_{N-1,s-1},\ s\geq2).
\]
The equality $f_d=x_0g_{d-1}$ follows from \eqref{eq-H-x0}.
We proceed by descending induction on $s$. Suppose
$2\leq s<d$ and $f_t=x_0g_{t-1}$ for all $t>s$.
Since every $\scrD_N[r]$ is $\C[x_0]$-linear, the above
identity for the right inverses and the defining recursions
\eqref{eq-canonical-recursion} give $f_s=x_0g_{s-1}$.

For $2\leq r\leq d$, we have
\[
\scrD_N[r]f_r
=x_0\scrD_N[r]g_{r-1}=0,
\]
since $g_{r-1}$ has PBW degree at most $r-1$ and each
differential monomial in $\scrD_N[r]$ has order $r$.
Thus \eqref{eq-canonical-recursion} gives
$f_1=-\rho_{N,1}(0)=0$.

Since powers of $w_0$ occur on the right in the PBW ordering,
\eqref{eq-S-x0} follows.
\end{proof}

For
\[
\lambda=(d^{a_d},(d-1)^{a_{d-1}},\ldots,2^{a_2})
\in\cP_{\geq2}(N),
\qquad a_d>0,
\]
define
\[
S_\lambda v_0
:=S^{(d)}_{(a_2,\ldots,a_d)}v_0.
\]
For the empty partition, put $S_\varnothing v_0=v_0$ and
$\varnothing_1=0$.

\begin{theorem}
\label{thm-main-basis}
For every $N\geq0$,
\[
\Sing_N(M_0)
:=\{v\in M_0[N]:w_{-1}v=0\}
=
\bigoplus_{\lambda\in\cP_{\geq2}(N)}
S_\lambda\,\C[w_0]v_0.
\]
Equivalently,
\begin{equation}
\label{eq-full-C-basis}
\left\{
S_\lambda w_0^rv_0:
\lambda\in\cP_{\geq2}(N),\ r\geq0
\right\}
\end{equation}
is a $\C$-basis of $\Sing_N(M_0)$.  In particular,
\begin{equation}
\label{eq-rank-main}
\rank_{\C[w_0]}\Sing_N(M_0)
=\#\cP_{\geq2}(N)
=p(N)-p(N-1),
\end{equation}
where $p(-1):=0$.  Moreover, for every $\ell\geq0$,
\begin{equation}
\label{eq-cutoff-dimension}
\dim\Sing_N^{\leq \ell}
=
\sum_{\lambda\in\cP_{\geq2}(N)}
\max\{\ell-\lambda_1+1,0\}.
\end{equation}
\end{theorem}

\begin{proof}
Fix $N\geq0$. The case of PBW degree zero was treated above.  For $d\geq1$,
Theorem~\ref{thm-singular-lifting} shows that the quotient
$\Sing_N^{\leq d}/\Sing_N^{\leq d-1}$ has a basis indexed by the tuples
$(a_2,\ldots,a_d)$ satisfying $2a_2+\cdots+da_d=N$.  Such a tuple is
equivalently a partition $\lambda$ of $N$ with no part equal to $1$ and
largest part at most $d$.  Repeated use of
Lemma~\ref{lem-x0-compatibility} identifies the corresponding image in the
quotient with the image of $S_\lambda w_0^{d-\lambda_1}v_0$.
Thus, for each $d$, the images in
$\Sing_N^{\leq d}/\Sing_N^{\leq d-1}$ of the vectors in
\eqref{eq-full-C-basis} of PBW degree $d$ form a basis.

To prove linear independence, suppose that a nontrivial finite
linear combination of the vectors in \eqref{eq-full-C-basis}
is zero. Let $D$ be the largest PBW degree occurring with nonzero
coefficient. If $D=0$, the combination is a nonzero scalar multiple
of $v_0$, which is impossible. For $D\geq1$, the classes of the
vectors of PBW degree $D$ form a basis of
$\Sing_N^{\leq D}/\Sing_N^{\leq D-1}$. Hence their coefficients
are zero, contradicting the choice of $D$.

To prove that these vectors span $\Sing_N(M_0)$, we proceed by
induction on the PBW degree. Let $d\geq1$ and
$u\in\Sing_N^{\leq d}$. Since the classes of the vectors of PBW
degree $d$ form a basis of
$\Sing_N^{\leq d}/\Sing_N^{\leq d-1}$, there is a linear
combination $v$ of these vectors such that $u-v\in\Sing_N^{\leq d-1}$.
The induction hypothesis applies to $u-v$, so $u$ is a linear
combination of the given vectors.

For $N\geq1$, the partitions of $N$ containing a part equal to $1$
are in bijection with the partitions of $N-1$, proving
\eqref{eq-rank-main}. For $N=0$, the formula follows from
$\#\cP_{\geq2}(0)=p(0)=1$ and $p(-1)=0$.
Since $S_\lambda w_0^rv_0$ has PBW degree $\lambda_1+r$,
the basis of $\Sing_N^{\leq\ell}$ consists of those vectors with
$0\leq r\leq\ell-\lambda_1$. Formula \eqref{eq-cutoff-dimension}
follows.
\end{proof}

\begin{corollary}
\label{cor-small-degrees}
For $0\leq N\leq8$, the $\C[w_0]$-basis of $\Sing_N(M_0)$
is indexed as follows.
\[
\begin{array}{c|l|c}
N&\cP_{\geq2}(N)&\rank_{\C[w_0]}\Sing_N(M_0)\\
\hline
0&\varnothing&1\\
1&\text{none}&0\\
2&(2)&1\\
3&(3)&1\\
4&(4),(2,2)&2\\
5&(5),(3,2)&2\\
6&(6),(4,2),(3,3),(2,2,2)&4\\
7&(7),(5,2),(4,3),(3,2,2)&4\\
8&(8),(6,2),(5,3),(4,4),(4,2,2),(3,3,2),(2,2,2,2)&7
\end{array}
\]
\end{corollary}

\begin{remark}
Every $W_1$-endomorphism of $M_0$ is determined by the image of $v_0$,
and that image may be any singular vector.  Hence evaluation at $v_0$
gives a vector-space isomorphism
\[
\End_{W_1}(M_0)\xrightarrow{\ \sim\ }\Sing(M_0).
\]
Under this identification, Theorem~\ref{thm-main-basis} gives a
basis of $\End_{W_1}(M_0)$ compatible with standard degree and
the PBW filtration.
\end{remark}

\section{Whittaker vectors for nonsingular characters}
\label{sec-nonsingular}

Nonsingular Whittaker modules were studied in
\cite{ZhaoLiu,LiuZhao2024}. In this section we use the ordered PBW differential operators
to recover the description of the Whittaker vectors in the universal module.

Recall that $P^+=\C[x_0,x_1,\ldots]=R[x_0]$, where
$R=\C[x_1,x_2,\ldots]$. By Theorem~\ref{thm-pbw-whittaker-action},
$\overline\Phi_a$ identifies $\ker(\scrD+a\Delta_0)$ with
$\operatorname{Wh}_a(M_a)$.

Let $\varepsilon_0:P^+\to R$ be evaluation at $x_0=0$, and define
the $R$-linear discrete integral $\sigma:P^+\to P^+$ by
\[
\sigma\binom{x_0}{m}=\binom{x_0}{m+1},\qquad m\geq0.
\]

\begin{proposition}
\label{prop-nonsingular-lifting}
For $a\neq0$, evaluation induces a vector-space isomorphism
\[
\varepsilon_0:\ker(\scrD+a\Delta_0)\xrightarrow{\ \sim\ }R
\]
with inverse
\[
g\longmapsto f=\sum_{r\geq0}(-a^{-1}\sigma\scrD)^r g.
\]
The sum is finite.  If $g$ is homogeneous of standard degree $N$,
then $f-g\in\bigoplus_{0\leq k<N}P^+[k]$.
\end{proposition}

\begin{proof}
The identities
\[
\Delta_0\sigma=\operatorname{id},\qquad
\sigma\Delta_0=\operatorname{id}-\varepsilon_0,\qquad
\varepsilon_0\sigma=0
\]
imply that, for $g\in R$,
\[
\begin{cases}
(\scrD+a\Delta_0)f=0,\\
\varepsilon_0(f)=g
\end{cases}
\quad\Longleftrightarrow\quad
(\operatorname{id}+a^{-1}\sigma\scrD)f=g.
\]
Since $\sigma$ preserves standard degree and $\scrD$ lowers it
by one, $\sigma\scrD$ is locally nilpotent. Hence
\[
(\operatorname{id}+a^{-1}\sigma\scrD)^{-1}
=\sum_{r\geq0}(-a^{-1}\sigma\scrD)^r,
\]
and the sum is finite. Thus the evaluation $\varepsilon_0$ is bijective with the stated inverse.

If $g$ is homogeneous of standard degree $N$, then
\[
(-a^{-1}\sigma\scrD)^r g\in P^+[N-r]
\qquad(0\leq r\leq N),
\]
and all terms with $r>N$ vanish. Therefore
$f-g\in\bigoplus_{0\leq k<N}P^+[k]$.
\end{proof}

By Proposition~\ref{prop-nonsingular-lifting}, 
$\overline\Phi_a\circ\varepsilon_0^{-1}$ is a vector-space
isomorphism from $R$ to $\operatorname{Wh}_a(M_a)$.
The images of the monomials of $R$ therefore form a basis of
$\operatorname{Wh}_a(M_a)$ indexed by all partitions.

\section{Explicit singular vectors in PBW degrees two and three}

\label{sec-explicit}

In this section we give explicit formulas for the basis vectors
of PBW degree two and a method for computing those of PBW
degree three.

\subsection{PBW degree two}
\label{subsec-pbw-degree-two}

For $m\geq1$, define
\begin{equation}
\label{eq-Z2m}
Z_{2m}:=(-1)^m\binom{2m}{m}w_{2m}
+\sum_{j=0}^{m-1}(-1)^{j+1}\binom{2m+2}{j+1}w_{2m-j}w_j
+(-1)^{m+1}\binom{2m+1}{m}w_m^2.
\end{equation}

\begin{proposition}
\label{prop-quadratic-family}
For every $m\geq1$, $Z_{2m}v_0$ is singular.  More precisely,
\begin{equation}
\label{eq-Z-S-relation}
Z_{2m}v_0
=
(-1)^{m+1}(m+1)!^2\binom{2m+1}{m}\,
S_{(2^m)}v_0.
\end{equation}
For $N>0$,
\[
\Sing_N^{\leq2}
=
\begin{cases}
\C Z_Nv_0,&N\text{ is even},\\
0,&N\text{ is odd}.
\end{cases}
\]
\end{proposition}

\begin{proof}
For $d=2$, after setting $t_2=-t_1$ in
\eqref{eq-H-expansion} we obtain 
\[
H^{(2)}_{0,m}
=(-1)^m\sum_{j=0}^{2m}(-1)^j
\frac{x_jx_{2m-j}}{(j+1)!(2m-j+1)!}.
\]
Combining the terms indexed by $j$ and $2m-j$ and comparing
with \eqref{eq-Z2m}, we find that the component of PBW degree
two of $\overline\Phi^{-1}(Z_{2m}v_0)$ is $(-1)^{m+1}(m+1)!^2\binom{2m+1}{m}H^{(2)}_{0,m}$.  It is therefore annihilated
by $\delta$.

The coefficient of $x_m^2$ in this PBW-degree-two term is
\[
c_m=(-1)^{m+1}\binom{2m+1}{m}.
\]
By \eqref{eq-D2}, it is the only term contributing to the order-two
correction, and
\[
\scrD_{2m}[2]\left(
(-1)^{m+1}(m+1)!^2\binom{2m+1}{m}H^{(2)}_{0,m}
\right)
=(m+1)c_mx_{2m-1}.
\]
The component of PBW degree one of
$\overline\Phi^{-1}(Z_{2m}v_0)$ is
\[
f_1=(-1)^m\binom{2m}{m}x_{2m}.
\]
so
\[
\delta f_1
=(-1)^m(2m+1)\binom{2m}{m}x_{2m-1}
=-(m+1)c_mx_{2m-1}.
\]
The two PBW-degree terms therefore satisfy the recursive equation in
Proposition~\ref{prop-pbw-recursion}, so $Z_{2m}v_0$ is singular. Any two singular vectors of standard degree $2m$ with this
highest PBW-degree component differ by an element of
$\Sing_{2m}^{\leq1}=0$. This proves \eqref{eq-Z-S-relation}. The final assertion follows from
$q_2(N)=1$ for positive even $N$ and $q_2(N)=0$ for odd $N$.
\end{proof}

For $m=1,2,3$, the operators $Z_{2m}$ are as follows. 
\begin{align*}
Z_2&=3w_1^2-4w_2w_0-2w_2,\\
Z_4&=6w_4-6w_4w_0+15w_3w_1-10w_2^2,\\
Z_6&=35w_3^2-56w_4w_2+28w_5w_1-4w_6(2w_0+5).
\end{align*}

\subsection{PBW degree three}
\label{subsec-pbw-degree-three}

Recall the formulas for $\scrD_N[2]$ and $\scrD_N[3]$ in
\eqref{eq-D2} and Proposition~\ref{prop-D3}, respectively.

\begin{proposition}
Let $p,q\geq0$, $N=2p+3q>0$, and
$H=H^{(3)}_{0,p,q}$. Then
\[
S^{(3)}_{(p,q)}v_0
=
\overline\Phi\left(
H-\rho_{N,2}\scrD_N[2]H
-\rho_{N,1}\scrD_N[3]H
\right),
\]
where the right inverses satisfy
\[
\rho_{N,1}(x_{N-1})=\frac{x_N}{N+1}
\]
and
\[
\rho_{N,2}(x_i x_{N-1-i})
=
(i+1)!(N-i)!
\sum_{j=0}^{i}
\frac{(-1)^{i-j}x_jx_{N-j}}
{(j+1)!(N-j+1)!},
\qquad
0\leq i\leq\left\lfloor\frac{N-1}{2}\right\rfloor.
\]
For $p=q=0$, we have $S^{(3)}_{(0,0)}v_0=w_0^3v_0$.
\end{proposition}

\begin{proof}
The coefficient of $x_j^2$ in $X(t_1)X(t_2)$ is
$e_2^j/((j+1)!)^2$. Thus the polynomials
$H^{(2)}_{a_1,a_2}$ with $a_1>0$ contain no square monomials.
By the definition of $\rho_{N,2}$,
$\partial_j^2\rho_{N,2}=0$ for every $j\geq1$.
Formula~\eqref{eq-D2} therefore gives
$\scrD_N[2]\rho_{N,2}=0$.

The formula for $\rho_{N,1}$ follows from its definition.
Let $F_i$ denote the right-hand side of the asserted formula
for $\rho_{N,2}(x_i x_{N-1-i})$. A direct calculation gives
\[
\delta F_i=x_i x_{N-1-i}
=\delta\rho_{N,2}(x_i x_{N-1-i}).
\]
Both $F_i$ and $\rho_{N,2}(x_i x_{N-1-i})$ belong to
$\operatorname{span}\{x_jx_{N-j}:0\leq j<N/2\}$, and by Lemma~\ref{lem-H-basis}, $\delta$ is injective on this
subspace. Hence
$F_i=\rho_{N,2}(x_i x_{N-1-i})$, proving the formula.

The recursion formula \eqref{eq-canonical-recursion} now gives
\[
f_2=-\rho_{N,2}\scrD_N[2]H,
\qquad
f_1=-\rho_{N,1}\scrD_N[3]H,
\]
which proves the assertion.
\end{proof}

\begin{remark}
\begin{enumerate}
\item[(i)]
A closed formula for the PBW coefficients of $S^{(3)}_{(p,q)}$
can be obtained by expanding the expressions in the proposition,
but the resulting finite sums are lengthy. In PBW degree
$d\geq4$, the recursion generally involves compositions containing
several right inverses, and the coefficient formulas become
more complicated.

\item[(ii)]
By Theorem~\ref{thm-main-basis}, a basis of $\Sing_N^{\leq3}$
for $N>0$ consists of a basis of $\Sing_N^{\leq2}$ together
with the vectors $S^{(3)}_{(p,q)}v_0$ for $p,q\geq0$ satisfying
$2p+3q=N$. These vectors are obtained by applying the proposition
to the corresponding polynomials $H^{(3)}_{0,p,q}$.
\end{enumerate}
\end{remark}

\begin{example}
For $(p,q)=(0,1)$, the proposition gives
\[
S^{(3)}_{(0,1)}v_0=\left(\frac18w_1^3-\frac14w_2w_1w_0+\frac18w_3w_0^2\right)v_0-\left(\frac14w_2w_1-\frac18w_3w_0\right)v_0.
\]
The component of PBW degree one is zero.

For $(p,q)=(1,1)$, both lower PBW-degree components are zero,
and
\[
S^{(3)}_{(1,1)}v_0=\left(-\frac1{144}w_5w_0^2+\frac1{48}w_4w_1w_0-\frac1{48}w_3w_1^2-\frac1{144}w_3w_2w_0+\frac1{72}w_2^2w_1\right)v_0.
\]
\end{example}

\section{Simplicity and structure of the two-parameter singular Whittaker modules}
\label{sec-simple-singular-family}

In this section we study the structure of the modules $\mathcal T(\alpha,\beta)$
and $L(\alpha,\beta)$ defined in
Subsection~\ref{subsec-two-parameter-modules}. In particular, we determine when the cyclic modules
$L(\alpha,\beta)$ are simple and describe their composition series.

Throughout this section, we use \eqref{eq-shift-coordinates}
to identify $\mathcal T(\alpha,\beta)$ with $\C[x,s]$
and its Whittaker space with $\C[s]$.

\subsection{Quadratic operators on the Whittaker space}
\label{subsec-quadratic-shifts}

As usual $\tau$ is the shift operator defined by
$(\tau f)(s)=f(s-1)$.

For each $f\in\C[s]$, there is a unique $W_1$-homomorphism
$M_0\to\mathcal T(\alpha,\beta)$ sending $v_0$ to $f$.
Since $Z_{2m}v_0$ is singular, its image $Z_{2m}f$ is also
singular. Thus each $Z_{2m}$ preserves $\C[s]$.

To describe the action of $Z_{2m}$ on $\C[s]$, we introduce the following polynomials. For $m\geq1$, define
\begin{equation*}
p_m(s):=(s+1-\alpha-\beta)\bigl((2m+1)(2-\alpha-\beta)-s\bigr)-(2m+1)(2m+2)(1-\alpha)(1-\beta).
\end{equation*}
In particular, 
\begin{equation}
\label{eq-quadratic-second-difference}
p_3(s)-2p_2(s)+p_1(s)=-8(1-\alpha)(1-\beta).
\end{equation}

\begin{proposition}
\label{prop-quadratic-density-action}
For $m\geq1$ and $f\in\C[s]$,
\begin{equation}
\label{eq-quadratic-density-action}
Z_{2m}f(s)=p_m(s)f(s-2m).
\end{equation}
\end{proposition}

\begin{proof}
Put $r=2m+2$ and $\Delta=X-Y$. We have
\[
Z_{r-2}+w_{r-1}w_{-1}
=\frac12\sum_{i=0}^{r}(-1)^i\binom ri
w_{r-1-i}w_{i-1}.
\]
Applying $\rho_{\alpha,\beta}$ and using
\eqref{eq-density-map} gives
\begin{equation}
\label{eq-quadratic-two-point-image} 
\rho_{\alpha,\beta}(Z_{r-2}+w_{r-1}w_{-1})=\Delta^r\partial_X\partial_Y-r\beta\Delta^{r-1}\partial_X+r\alpha\Delta^{r-1}\partial_Y-r(r-1)\alpha\beta\Delta^{r-2}.
\end{equation}
After restriction to the Whittaker space $\C[s]$, the following
identities hold as operators on $\C[s]$:
\[
w_{-1}=0,\qquad
\Delta=-\tau,\qquad
\partial_X=-\partial_Y,\qquad
\partial_Y=(s+1-\alpha-\beta)\tau^{-1}.
\]
Using $\tau s=(s-1)\tau$ and $r=2m+2$, we obtain
$Z_{2m}f(s)=p_m(s)(\tau^{2m}f)(s)=p_m(s)f(s-2m)$ for every $f\in\C[s]$.
\end{proof}

\subsection{Simplicity criterion}
\label{subsec-complete-simplicity}

\begin{theorem}
\label{thm-two-parameter-simplicity}
For $\alpha,\beta\in\C$, the following are equivalent:
\begin{enumerate}[label=(\roman*)]
\item $L(\alpha,\beta)$ is simple;
\item $\mathcal T(\alpha,\beta)$ is simple;
\item $\alpha\neq1$ and $\beta\neq1$.
\end{enumerate}
When these conditions hold, $L(\alpha,\beta)=\mathcal T(\alpha,\beta)$.
\end{theorem}

\begin{proof}
Assume $\alpha\neq1$ and $\beta\neq1$, and let  $L=L(\alpha,\beta)$. Assume that $N$ is a nonzero
submodule of $L$.  Since $w_{-1}=\partial_x$ acts locally nilpotently on
$\mathcal T(\alpha,\beta)=\C[x,s]$, applying a suitable power
of $w_{-1}$ to a nonzero element of $N$ gives a nonzero
element of $N\cap\C[s]$. Since $w_0$ acts on $\C[s]$
by multiplication by $s$, this intersection is a nonzero
ideal of $\C[s]$. Hence $N\cap\C[s]=h(s)\C[s]$
for some nonzero polynomial $h$. By
\eqref{eq-quadratic-density-action},
\[
h(s)\mid p_m(s)h(s-2m),\qquad m=1,2,3.
\]
If $h$ is nonconstant, choose a root $z$ of minimal real part.
Then $h(z-2m)\neq0$, so all three $p_m(z)$ vanish, contradicting
\eqref{eq-quadratic-second-difference}. Thus $1\in N$, and  $L=U(W_1)\cdot1 = N$.
Hence $L$ is simple.

To prove $L=\mathcal T(\alpha,\beta)$, put
$J=w_{-1}L\cap\C[s]$. Since $[w_0,w_{-1}]=-w_{-1}$,
$J$ is an ideal of $\C[s]$. Also, $J$ contains $s$, because
$w_{-1}w_1 1=2s$.
Formula~\eqref{eq-quadratic-two-point-image} shows that
$\rho_{\alpha,\beta}(Z_{2m}+w_{2m+1}w_{-1})$ commutes with
$\rho_{\alpha,\beta}(w_{-1})=\partial_X+\partial_Y$ because 
each of $X-Y$, $\partial_X$, and $\partial_Y$ does so.
Thus $Z_{2m}+w_{2m+1}w_{-1}$ acts invariantly on  $w_{-1}L$
and acts as $Z_{2m}$ on its intersection with $\C[s]$.
Using the  same root argument as above applied to $J$ gives $1\in w_{-1}L$.
Hence $L$ contains a polynomial $x+f(s)$, and  since $\C[s]\subseteq L$,  $x \in L$.
Since $x\in L$ and $L$ is stable under $w_0$, we have $(w_0-1)^k x=xs^k\in L$ for all $k\geq0$. Thus $x\C[s]\subseteq L$, and hence $\C[s]+x\C[s]\subseteq L$.
Suppose now that
$V_m=\sum_{j=0}^m x^j\C[s]\subseteq L$, for $m\geq1$.
Formula~\eqref{eq-two-parameter-shift-action} gives, modulo $V_m$,
\[
w_1x^m\equiv x^{m+1}(m+2s),\qquad
w_{m+1}1\equiv(m+2)x^{m+1}s.
\]

Subtracting a suitable multiple of the second congruence from the first implies $x^{m+1}\in L$. Applying $\C[w_0]$ to $x^{m+1}$ then gives $V_{m+1}\subseteq L$.
This proves $L=\mathcal T(\alpha,\beta)$ and hence
the simplicity of $\mathcal T(\alpha,\beta)$.

The case when $\alpha=1$ or $\beta=1$ is treated in detail in the next subsection. In particular, the exact sequences in Proposition~\ref{prop-two-parameter-exact-sequences} show that both $L(\alpha,\beta)$ and $\mathcal T(\alpha,\beta)$ have nonzero proper submodules. Hence neither is simple. \end{proof}

\subsection{The exceptional parameter values}
\label{subsec-reducible-cases}

In this subsection, we use the realization of $\mathcal T(\alpha,\beta)$ on $\C[x,y]$ with action determined by $\rho_{\alpha,\beta}$ and \eqref{action-X-Y}.

Recall the tensor density modules $\mathcal F_\gamma$ introduced  in \S \ref{subsec-two-parameter-modules}. We use $x$ as the polynomial variable in $\mathcal F_\gamma=\C[x]$, with action $(f\partial_x)\cdot h=fh'+\gamma f'h$ for $f,h\in\C[x]$. Write $\mathcal F_\gamma^\circ=U(W_1)\cdot1\subseteq\mathcal F_\gamma$. Then $\mathcal F_\gamma^\circ=\mathcal F_\gamma$ for $\gamma\neq0$, while $\mathcal F_0^\circ=\C$. It is well known that $\mathcal F_\gamma^\circ$ is simple for every $\gamma$.

For $F(x,y)=\sum_{j\geq0}f_j(x)y^j$, define
\[
\pi_y(F)=F(x,0)=f_0(x),\qquad \pi_x(F)=\sum_{j\geq0}f_j^{(j)}(x-1).
\]
\begin{proposition}
\label{prop-two-parameter-exact-sequences}
For every $\alpha,\beta\in\C$, there are nonsplit exact sequences
\[
\begin{gathered}
0\longrightarrow \mathcal T(\alpha,0)
\xrightarrow{\ y\ }\mathcal T(\alpha,1)
\xrightarrow{\ \pi_y\ }\mathcal F_\alpha\longrightarrow0,\\
0\longrightarrow \mathcal T(0,\beta)
\xrightarrow{\ \partial_x-y\ }\mathcal T(1,\beta)
\xrightarrow{\ \pi_x\ }\mathcal F_\beta\longrightarrow0.
\end{gathered}
\]
They restrict to nonsplit exact sequences
\begin{equation}
\label{eq-cyclic-exceptional-sequences}
\begin{gathered}
0\longrightarrow L(\alpha,0)
\xrightarrow{\ y\ }L(\alpha,1)
\xrightarrow{\ \pi_y\ }\mathcal F_\alpha^\circ\longrightarrow0,\\
0\longrightarrow L(0,\beta)
\xrightarrow{\ \partial_x-y\ }L(1,\beta)
\xrightarrow{\ \pi_x\ }\mathcal F_\beta^\circ\longrightarrow0.
\end{gathered}
\end{equation}
\end{proposition}

\begin{proof}  Write $V=\C[x,y]$ for the common underlying vector space of the modules $\mathcal T(\alpha,\beta)$.
The Weyl algebra relations for $X,Y,\partial_X,\partial_Y$ give, for every $u\in U(W_1)$,
\begin{equation}
\label{eq-density-homomorphisms}
\begin{aligned}
\partial_X\rho_{0,\beta}(u)
&=\rho_{1,\beta}(u)\partial_X,\\
\partial_Y\rho_{\alpha,0}(u)
&=\rho_{\alpha,1}(u)\partial_Y.
\end{aligned}
\end{equation}
Equations~\eqref{eq-density-homomorphisms} show that $\partial_X:\mathcal T(0,\beta)\to\mathcal T(1,\beta)$ and $\partial_Y:\mathcal T(\alpha,0)\to\mathcal T(\alpha,1)$ are $W_1$-homomorphisms. On $V$, these maps are $\partial_x-y$ and $y$, respectively.

Using the definitions of $\pi_y$ and $\pi_x$, it is easy to verify the following identities of maps $V\to\C[x]$:
\[
\begin{aligned}
\pi_yX&=x\pi_y,&
\pi_y\partial_X&=\partial_x\pi_y,&
\pi_y\partial_Y&=0,\\
\pi_xY&=x\pi_x,&
\pi_x\partial_Y&=\partial_x\pi_x,&
\pi_x\partial_X&=0.
\end{aligned}
\]
For every polynomial $f$, we also have $f(Y)\partial_Y+f'(Y)=\partial_Yf(Y)$ and $f(X)\partial_X+f'(X)=\partial_Xf(X)$. Together with \eqref{eq-density-map}, these identities show that $\pi_y$ and $\pi_x$ are $W_1$-homomorphisms to $\mathcal F_\alpha$ and $\mathcal F_\beta$, respectively.

The maps $y$ and $\partial_x-y$ are injective, since each increases the $y$-degree of every nonzero polynomial by one. Moreover, both quotient maps $\pi_x$ and $\pi_y$ are surjective: for every $g\in\C[x]$, we have $\pi_y(g(x))=g(x)$ and $\pi_x(g(x+1))=g(x)$.

Clearly, $\ker\pi_y=yV$. For $F=\sum_j f_j(x)y^j$, repeated use of the relation $f(x)y^j\equiv f'(x)y^{j-1}\pmod{(\partial_x-y)V}$ for $j\geq1$ gives
\[
F\equiv\sum_j f_j^{(j)}(x)=(\pi_x(F))(x+1)\pmod{(\partial_x-y)V}.
\]
Thus $\ker\pi_x=(\partial_x-y)V$, proving  exactness of the first two sequences.

We have
\[
y\cdot1=(w_0-\alpha)1\in L(\alpha,1),\qquad
(\partial_x-y)1=(\beta-w_0)1\in L(1,\beta),\qquad
\pi_y(1)=\pi_x(1)=1.
\]
The sufficiency direction of Theorem~\ref{thm-two-parameter-simplicity} gives $L(\alpha,0)=\mathcal T(\alpha,0)$ when $\alpha\neq1$ and $L(0,\beta)=\mathcal T(0,\beta)$ when $\beta\neq1$.   In each case, the kernel of the quotient map is already contained in the cyclic submodule to which we restrict. Hence the restricted sequences are exact in these cases.

It remains to consider $\alpha=\beta=1$. The $W_1$-homomorphisms $\pi_x,\pi_y:L(1,1)\to\mathcal F_1$ are equal, since $L(1,1)=U(W_1)\cdot1$ and $\pi_x(1)=\pi_y(1)=1$. For $F\in V$ with $yF\in L(1,1)$, we have
\[
0=\pi_y(yF)=\pi_x(yF)=\partial_x\pi_x(F).
\]
Thus $\pi_x(F)$ is constant. In $\mathcal T(1,0)$, we already proved that $\ker\pi_x=(\partial_x-y)L(0,0)\subseteq L(1,0)$. Therefore $F-\pi_x(F)\in L(1,0)$, and hence $F\in L(1,0)$. This proves exactness of the first sequence in \eqref{eq-cyclic-exceptional-sequences} for $\alpha=1$.

On the other hand, $yL(1,0)=(\partial_x-y)L(0,1)=U(W_1)y$. Since the restrictions of $\pi_x$ and $\pi_y$ to $L(1,1)$ are equal, the second sequence in \eqref{eq-cyclic-exceptional-sequences} is exact for $\beta=1$ as well.

Finally, none of these sequences splits: each quotient is a nonzero weight module on the one hand, while  the middle terms are free over $\C[w_0]$ on the other. \end{proof}

\begin{corollary}
\label{cor-two-parameter-composition}
If $\alpha\neq1$, then $L(\alpha,1)$ has length two, with simple socle $yL(\alpha,0)$ and quotient $\mathcal F_\alpha^\circ$. If $\beta\neq1$, then $L(1,\beta)$ has length two, with simple socle $(\partial_x-y)L(0,\beta)$ and quotient $\mathcal F_\beta^\circ$.

For $L(1,1)$, define
\[
K:=U(W_1)y^2=y(\partial_x-y)\mathcal T(0,0).
\]
Then
\begin{equation*}
\operatorname{soc}L(1,1)=K\cong L(0,0),\qquad
L(1,1)/K\cong\C\oplus\mathcal F_1.
\end{equation*}
In particular, $L(1,1)$ has length three.
\end{corollary}

\begin{proof}
The first two assertions follow from the nonsplit extensions of simple modules in \eqref{eq-cyclic-exceptional-sequences}.

The composition $L(0,0)\xrightarrow{\partial_x-y}L(1,0)\xrightarrow{y}L(1,1)$ identifies $L(0,0)$ with $K$. Thus $K$ is simple. The identities $w_{-1}(y+1)=0$ and $(w_0-1)(y+1)=y^2\in K$ show that $y+1+K$ generates a submodule of $L(1,1)/K$ with only positive $w_0$-weights. Since $\pi_y(y+1)=1$, this submodule maps onto $\mathcal F_1$ and intersects $U(W_1)y/K\cong\C$ trivially, since the latter has weight zero. Hence $L(1,1)/K\cong\C\oplus\mathcal F_1$.

A simple submodule not contained in $K$ would embed in the weight module $L(1,1)/K$, contradicting the fact that $L(1,1)$ has no nonzero weight submodules. Hence $\operatorname{soc}L(1,1)=K$. \end{proof}

\begin{corollary}
\label{cor-two-parameter-cyclicity}
The module $\mathcal T(\alpha,\beta)$ is generated by $1$ precisely when
\[
(\alpha,\beta)\notin\{(0,1),(1,0),(1,1)\}.
\]
In the remaining three cases,
\[
\mathcal T(\alpha,\beta)/L(\alpha,\beta)\cong\mathcal F_1.
\]
\end{corollary}

\begin{proof}
For $\alpha\neq1$ and $\beta\neq1$, apply Theorem~\ref{thm-two-parameter-simplicity}. For $\alpha\neq1$, the sequences in Proposition~\ref{prop-two-parameter-exact-sequences} give $\mathcal T(\alpha,1)/L(\alpha,1)\cong\mathcal F_\alpha/\mathcal F_\alpha^\circ$. This quotient is zero unless $\alpha=0$, in which case $\mathcal F_0/\C\cong\mathcal F_1$. The case $\alpha=1$ and $\beta\neq1$ is analogous.

For $\alpha=\beta=1$, the two sequences with quotient map $\pi_y$ give
\[
\mathcal T(1,1)/L(1,1)\cong\mathcal T(1,0)/L(1,0)\cong\mathcal F_1.
\]
\end{proof}

\section{Relations to other works and further applications}
\label{sec-further-applications}

\subsection{Annihilators and singular vectors}
\label{subsec-symmetrization-comparison}

Recently, Conley and Goode \cite{ConleyGoode} developed a method
for computing annihilators and used it to give new proofs of the
descriptions, due to Conley and Martin \cite{ConleyMartin},
of the annihilators in $U(W_1)$ of the tensor density
modules $\mathcal F_\gamma$. For $\gamma=0,1$, these
annihilators coincide and are generated by one element of
PBW degree two. For $\gamma\notin\{0,1\}$, they are generated
by two explicit elements of PBW degrees two and three.
The common annihilator of these modules is also determined:
\[
\bigcap_{\gamma\in\C}
\operatorname{Ann}_{U(W_1)}\mathcal F_\gamma
=\langle Z_2+w_3w_{-1}\rangle,
\]
where the brackets denote the generated two-sided ideal.
Their approach uses the adjoint $\mathfrak{sl}_2$-structure
of $U(W_1)$ in PBW degrees two and three to identify relations.

A natural further problem is to find explicit generators for
$\operatorname{Ann}_{U(W_1)}L(\alpha,\beta)$. For all
$\alpha,\beta\in\C$, we have
\[
\operatorname{Ann}_{U(W_1)}L(\alpha,\beta)
=\operatorname{Ann}_{U(W_1)}\mathcal T(\alpha,\beta)
=\ker\rho_{\alpha,\beta}.
\]
Indeed, Section~\ref{sec-simple-singular-family} gives
$\partial_Y\partial_XV\subseteq L(\alpha,\beta)$; the equalities
then follow from the faithfulness of $V$ and the fact that
$\mathcal D_2$ has no zero divisors.

Our formulas for the $w_{-1}$-action on $M_0$ may lead to a
construction of the adjoint lowest-weight elements used in
\cite{ConleyGoode}. Indeed,
$w_{-1}(uv_0)=[w_{-1},u]v_0$, so singularity implies
$[w_{-1},u]\in U(W_1)w_{-1}$. Adding an element of
$U(W_1)w_{-1}$ to $u$ leaves $uv_0$ unchanged, since
$w_{-1}v_0=0$. We seek such an addition so that the modified
element commutes with $w_{-1}$. For example,
\[
[w_{-1},Z_2+w_3w_{-1}]=0,\qquad
(Z_2+w_3w_{-1})v_0=Z_2v_0.
\]
The image of $Z_2+w_3w_{-1}$ under $\rho_{\alpha,\beta}$
is given by \eqref{eq-quadratic-two-point-image}.
Such constructions may help identify relations in
$\ker\rho_{\alpha,\beta}$. To prove that these relations
generate the entire kernel, one would then need to verify
the hypotheses of the generation criteria in
\cite{ConleyGoode} for suitable parameter values.

\subsection{Virasoro singular vectors and Whittaker modules}
\label{subsec-further-virasoro}

Classical results on singular vectors and the structure of
Verma modules over the Virasoro algebra $\mathrm{Vir}$ are due
to Feigin and Fuchs \cite{FeiginFuchs}; see also
\cite{Astashkevich}. Further results include explicit formulas
for singular vectors \cite{BenoitSaintAubin,Watts} and the
classification of simple Whittaker modules with a fixed
nonsingular character \cite{OndrusWiesner}.

For $m,n\leq1$, the $\mathrm{Vir}$ relations reduce to
$[L_m,L_n]=(m-n)L_{m+n}$. Hence the assignment
$w_j\mapsto L_{-j}$ identifies $W_1$ with the subalgebra
spanned by $L_n$, $n\leq1$.  By the PBW theorem, the restriction of
a Virasoro Verma module $V(\kappa,h)$ is obtained from
$M_0$ by specializing its right $w_0$-action to $h$.
Consequently, our singular vectors specialize to
quasiprimary vectors, that is, vectors annihilated by $L_1$,
with coefficients polynomial in $h$.

Our PBW reordering procedure can be extended to compute
the $L_2$-action. Since $L_1$ and $L_2$ generate the positive
Virasoro subalgebra, this would give explicit equations for
determining which quasiprimary vectors are singular in
$V(\kappa,h)$. For a character $\psi$ of this subalgebra,
the universal Whittaker module with fixed central character
restricts to $M_{\psi(L_1)}$. Our formulas therefore describe
the solutions of $(L_1-\psi(L_1))v=0$, leaving the additional
equation $(L_2-\psi(L_2))v=0$ to be studied. In particular,
our bases of $\Sing(M_0)$ apply when $\psi(L_1)=0$.
Computing the $L_2$-action and solving the resulting equations
for singular and Whittaker vectors over the Virasoro algebra
are beyond the scope of this paper.

\section*{Index of notation}

\begingroup
\small
\begin{longtable}{@{}>{\raggedright\arraybackslash}p{0.25\textwidth}
                    >{\raggedright\arraybackslash}p{0.48\textwidth}
                    >{\raggedright\arraybackslash}p{0.17\textwidth}@{}}
\toprule
\textbf{Notation} & \textbf{Description} & \textbf{Defined in}\\
\midrule
\endfirsthead
\toprule
\textbf{Notation} & \textbf{Description} & \textbf{Defined in}\\
\midrule
\endhead
$W_1$, $w_j$, $W_{\geq0}$ & polynomial vector fields, their standard basis, and the subalgebra with indices $j\geq0$ & \S\ref{subsec-w1}\\
$M_a$, $v_a$ & universal Whittaker module of type $a$ and its generating Whittaker vector & \S\ref{subsec-universal-whittaker}\\
$\operatorname{Wh}_a(M)$, $\Sing(M)$ & kernel of $w_{-1}-a$; its singular case $a=0$ & \S\ref{subsec-universal-whittaker}\\
$\mathcal F_\gamma$ &  tensor density module of weight $\gamma$ & \S\ref{subsec-two-parameter-modules}\\
$\mathcal D_2$, $\rho_{\alpha,\beta}$ & second Weyl algebra and the  homomorphism $U(W_1)\to\mathcal D_2$ & \S\ref{subsec-two-parameter-modules}\\
$\mathcal T(\alpha,\beta)$, $L(\alpha,\beta)$ & The  module $\C[x,y]$ via $\rho_{\alpha,\beta}$, and the submodule generated by $1$ & \S\ref{subsec-two-parameter-modules}\\
$P$, $P^+$, $R$ & polynomial algebras in $x_j$ for $j\geq-1$, $j\geq0$, and $j\geq1$, respectively & \S\ref{subsec-polynomial-notation}\\
$P^+[N]$, $P_{N,d}$ & polynomials of standard degree $N$; those also of PBW degree $d$ & \S\ref{subsec-polynomial-notation}\\
$\cP$, $\cP_{\geq2}(N)$, $p(N)$ & all partitions; partitions of $N$ with no part $1$; the partition function & \S\ref{subsec-polynomial-notation}\\
$\Phi$, $\mathcal N$ & ordered PBW identification $P\to U(W_1)$ and operator lift $T\mapsto\Phi T\Phi^{-1}$ & \S\ref{subsec-pbw-normal-lifts}\\
$\mathcal E_r$ & space of formal differential operators with linear coefficients used for PBW reordering & \S\ref{subsec-pbw-reordering}\\
$E_j$, $\pi_r$ & operators that reorder the coefficients of formal differential operators & \S\ref{subsec-pbw-reordering}\\
$A_{j_1,\ldots,j_n}$, $D_{j_1,\ldots,j_n}$ & ordered PBW differential operators for the adjoint and left actions of $w_{-1}$ & \S\ref{subsec-A-D-operators}\\
$\overline\Phi_a$, $\overline\Phi$ & ordered PBW identification $P^+\to M_a$ and its specialization at $a=0$ & \S\ref{sec-whittaker-equation}\\
$\tau_0$, $\Delta_0$ & translation $x_0\mapsto x_0+1$ and forward difference $\tau_0-\operatorname{id}$ & \S\ref{sec-whittaker-equation}\\
$\scrD_N$, $\scrD$ & singular Whittaker differential operator in standard degree $N$ and on all of $P^+$ & \S\ref{sec-whittaker-equation}\\
$\scrD_N[r]$ & component of $\scrD_N$ of differential order $r$ & \S\ref{subsec-differential-order}\\
$\delta_N$, $\delta$ & first-order component $\sum_{j=1}^N(j+1)x_{j-1}\partial_j$ and its global version & \S\ref{subsec-differential-order}\\
$M_0[N]$, $F_dM_0$ & component of standard degree $N$ and subspace of PBW degree at most $d$ & \S\ref{subsec-pbw-recursion}\\
$\Sing_N(M_0)$, $\Sing_N^{\leq d}$ & singular space in standard degree $N$ and its PBW filtration & \S\ref{subsec-pbw-recursion}\\
$X(t)$, $H^{(d)}_{a_1,\ldots,a_d}$ & generating series and coefficients of its $d$-fold product in elementary symmetric polynomials & \S\ref{subsec-kernel-first-order}\\
$\rho_{N,d}$, $q_d(N)$ & chosen right inverse of $\delta:P_{N,d}\to P_{N-1,d}$; dimension of $\ker(\delta|_{P_{N,d}})$ & \S\ref{subsec-kernel-first-order}\\
$S^{(d)}_{\mathbf a}$, $S_\lambda$ & PBW-ordered elements whose images in $M_0$ form the recursively constructed singular bases & \S\ref{subsec-canonical-singular}, \S\ref{sec-main-basis}\\
$\varepsilon_0$, $\sigma$ & evaluation at $x_0=0$ and the discrete integral satisfying $\Delta_0\sigma=\operatorname{id}$ & \S\ref{sec-nonsingular}\\
$Z_{2m}$ & explicit elements of PBW degree two with $Z_{2m}v_0\in\Sing_{2m}(M_0)$ & \S\ref{subsec-pbw-degree-two}\\
$\mathcal F_\gamma^\circ$ & cyclic submodule $U(W_1)\cdot1$ of $\mathcal F_\gamma$ & \S\ref{subsec-reducible-cases}\\
\bottomrule
\end{longtable}
\endgroup

\subsection*{Disclosure of the use of AI and AI-assisted tools}
OpenAI's ChatGPT 5.6 was used during manuscript drafting, language and structural editing, and some example computations.  The authors independently checked all mathematical statements, proofs, calculations, references, and final wording, and take full responsibility for the content of the paper.


\begin{thebibliography}{99}

\bibitem{AdamovicLuZhao}
D.~Adamovi\'c, R.~L\"u, and K.~Zhao,
\newblock Whittaker modules for the affine Lie algebra $A_1^{(1)}$,
\newblock \emph{Adv. Math.} \textbf{289} (2016), 438--479.

\bibitem{AdamovicMoller}
D.~Adamovi\'c and S.~M\"oller,
\newblock Character identities between affine and Virasoro
vertex operator algebra modules,
\newblock \emph{Math. Z.} \textbf{313} (2026), Paper No.~87.

\bibitem{AdamovicPedicTomic}
D.~Adamovi\'c and V.~Pedi\'c Tomi\'c,
\newblock Whittaker modules for $\widehat{\mathfrak{gl}}$
and $\mathcal W_{1+\infty}$-modules which are not tensor products,
\newblock \emph{Lett. Math. Phys.} \textbf{113} (2023),
Paper No.~39.

\bibitem{Astashkevich}
A.~Astashkevich,
\newblock On the structure of Verma modules over Virasoro
and Neveu--Schwarz algebras,
\newblock \emph{Comm. Math. Phys.} \textbf{186} (1997),
no.~3, 531--562.

\bibitem{BenoitSaintAubin}
L.~Benoit and Y.~Saint-Aubin,
\newblock Degenerate conformal field theories and explicit
expressions for some null vectors,
\newblock \emph{Phys. Lett. B} \textbf{215} (1988), 517--522.

\bibitem{BilligIngallsNasr}
Y.~Billig, C.~Ingalls, and A.~Nasr,
\newblock $\mathcal A\mathcal V$ modules of finite type on affine space,
\newblock \emph{J. Algebra} \textbf{623} (2023), 481--495;
arXiv:2002.08388 (2020).

\bibitem{BuzagloEtAl}
L.~Buzaglo, X.~He, T.~A.~Pham, H.~Tan,
G.~S.~Vishwa, and K.~Zhao,
\newblock On the boundary Carrollian conformal algebra,
\newblock \emph{Lett. Math. Phys.} \textbf{116} (2026),
Paper No.~86.

\bibitem{ConleyGoode}
C.~H.~Conley and W.~Goode,
\newblock An approach to annihilators in the context of vector
field Lie algebras,
\newblock \emph{Expo. Math.} \textbf{43} (2025), no.~2,
Paper No.~125600, 23~pp.; arXiv:2403.01728.

\bibitem{ConleyMartin}
C.~H.~Conley and C.~Martin,
\newblock Annihilators of tensor density modules,
\newblock \emph{J. Algebra} \textbf{312} (2007),
no.~1, 495--526.

\bibitem{DurovEtAl}
N.~Durov, S.~Meljanac, A.~Samsarov, and Z.~\v{S}koda,
\newblock A universal formula for representing Lie algebra
generators as formal power series with coefficients in the
Weyl algebra,
\newblock \emph{J. Algebra} \textbf{309} (2007),
no.~1, 318--359.

\bibitem{FeiginFuchs}
B.~L.~Feigin and D.~B.~Fuchs,
\newblock Verma modules over the Virasoro algebra,
\newblock in \emph{Topology},
Lecture Notes in Mathematics, vol.~1060,
Springer, Berlin, 1984, pp.~230--245.

\bibitem{FeinsilverSchott}
P.~Feinsilver and R.~Schott,
\newblock Vector fields and their duals,
\newblock \emph{Adv. Math.} \textbf{149} (2000),
no.~2, 182--192.

\bibitem{FutornyGuoXueZhao}
V.~Futorny, X.~Guo, Y.~Xue, and K.~Zhao,
\newblock Smooth representations of affine Kac-Moody algebras,
\newblock \emph{Adv. Math.} \textbf{481} (2025),
Paper No.~110559.

\bibitem{GrantcharovSerganova}
D.~Grantcharov and V.~Serganova,
\newblock Simple weight modules with finite weight multiplicities
over the Lie algebra of polynomial vector fields,
\newblock \emph{J. Reine Angew. Math.} \textbf{792} (2022),
93--114.

\bibitem{GuoLiuLuZhao}
X.~Guo, G.~Liu, R.~L\"u, and K.~Zhao,
\newblock Simple Witt modules that are finitely generated
over the Cartan subalgebra,
\newblock \emph{Mosc. Math. J.} \textbf{20} (2020),
no.~1, 43--65.

\bibitem{KrizkaSomberg}
L.~K\v{r}i\v{z}ka and P.~Somberg,
\newblock Conformal Galilei algebras, symmetric polynomials
and singular vectors,
\newblock \emph{Lett. Math. Phys.} \textbf{108} (2018),
no.~1, 1--44.

\bibitem{LiuLi}
G.~Liu and M.~Li,
\newblock Category $\mathcal O$ for the Lie algebra of vector
fields on the line,
\newblock arXiv:2208.03893.

\bibitem{LiuLuZhao}
G.~Liu, R.~L\"u, and K.~Zhao,
\newblock Irreducible Witt modules from Weyl modules and
$\mathfrak{gl}_n$-modules,
\newblock \emph{J. Algebra} \textbf{511} (2018), 164--181.

\bibitem{LiuZhao2024}
G.~Liu and Y.~Zhao,
\newblock A category equivalence on the Lie algebra of
polynomial vector fields,
\newblock \emph{J. Algebra} \textbf{657} (2024), 402--420.

\bibitem{Mathieu}
O.~Mathieu,
\newblock Classification of Harish-Chandra modules over
the Virasoro Lie algebra,
\newblock \emph{Invent. Math.} \textbf{107} (1992),
no.~2, 225--234.

\bibitem{MazorchukZhao}
V.~Mazorchuk and K.~Zhao,
\newblock Simple Virasoro modules which are locally finite
over a positive part,
\newblock \emph{Selecta Math. (N.S.)} \textbf{20} (2014),
no.~3, 839--854.

\bibitem{OndrusWiesner}
M.~Ondrus and E.~Wiesner,
\newblock Whittaker modules for the Virasoro algebra,
\newblock \emph{J. Algebra Appl.} \textbf{8} (2009),
no.~3, 363--377.

\bibitem{PhamOrbit}
T.~A.~Pham,
\newblock The orbit method for the Virasoro algebra,
\newblock arXiv:2504.14670 (2025).

\bibitem{TanZhao}
H.~Tan and K.~Zhao,
\newblock $\mathcal W_n^+$- and $\mathcal W_n$-module
structures on $U(\mathfrak h_n)$,
\newblock \emph{J. Algebra} \textbf{424} (2015), 357--375.

\bibitem{TanZhao2018}
H.~Tan and K.~Zhao,
\newblock Irreducible modules over Witt algebras
$\mathcal W_n$ and over $\mathfrak{sl}_{n+1}(\C)$,
\newblock \emph{Algebr. Represent. Theory}
\textbf{21} (2018), no.~4, 787--806.

\bibitem{Watts}
G.~M.~T.~Watts,
\newblock Explicit expressions for Virasoro singular vectors,
\newblock \emph{J. High Energy Phys.} \textbf{2025} (2025),
no.~4, Paper No.~131.

\bibitem{XueLu}
Y.~Xue and R.~L\"u,
\newblock Classification of simple bounded weight modules of
the Lie algebra of vector fields on $\C^n$,
\newblock \emph{Israel J. Math.} \textbf{253} (2023),
no.~1, 445--468; arXiv:2001.04204 (2020).

\bibitem{ZhaoLiu}
Y.~Zhao and G.~Liu,
\newblock Whittaker category for the Lie algebra of
polynomial vector fields,
\newblock \emph{J. Algebra} \textbf{605} (2022), 74--88.

\end{thebibliography}
\end{document}